\documentclass[11pt]{amsart}
\usepackage{setspace}
\usepackage{amsmath, amsfonts, amsthm, amstext, amssymb, xspace, float}
\usepackage{eucal}
\usepackage{amssymb,latexsym, mathtools}
\usepackage{graphicx, svg} % Required for inserting images
\usepackage{tikz}
\usepackage{amsmath,amssymb,amsthm,enumitem,stmaryrd,mathrsfs}
\usepackage[all]{xy}

\newtheorem{ThmAlpha}{Theorem}

\usepackage{mathtools}

\usepackage{tikz-cd}
\usetikzlibrary{arrows}
\usepackage{thm-restate,hyperref}

\theoremstyle{plain}
\newtheorem{theorem}{Theorem}[section]
\newtheorem{lemma}[theorem]{Lemma}
\newtheorem{cor}[theorem]{Corollary}
\newtheorem{prop}[theorem]{Proposition}

\newtheorem*{lemma*}{Lemma}
\newtheorem*{cor*}{Corollary}
\newtheorem*{theorem*}{Theorem}
\newtheorem*{example*}{Example}

\theoremstyle{definition}

\newtheorem{example}[theorem]{Example}
\newtheorem{remark}[theorem]{Remark}
\newtheorem{construction}[theorem]{Construction}
\newtheorem{problem*}{Problem}
\newtheorem{definition}[theorem]{Definition}

\theoremstyle{remark}

\newtheorem*{fact*}{Fact}

\newcommand{\R}{\mathbb R}
\newcommand{\Q}{\mathbb Q}
\newcommand{\Z}{\mathbb Z}
\newcommand{\C}{\mathbb C}

\newcommand{\im}{\operatorname{im}}
\newcommand{\res}{\operatorname{res}}

\newcommand{\coker}{\operatorname{coker}}

\newcommand{\colim}{\operatorname*{colim}}

\newcommand{\phii}{\varphi}

\newcommand{\op}[1]{\operatorname{{#1}}}

\newcommand{\tmf}{\mathit{tmf}}

\newcommand{\mc}[1]{\mathcal{{#1}}}

\begin{document}

\begin{abstract}
Let $p$ be an odd prime. We relate smooth nontrivial $C_p$-actions on exotic spheres to equivariant stable homotopy theory, allowing us to recover, refine, and generalize many classical results about group actions on exotic spheres. 
We show that all exotic spheres of dimension less than $2p^3-2p^2+2p-5$ admit smooth nontrivial $C_p$-actions for primes $p \geq 5$. We also show that many explicit infinite families of exotic spheres admit smooth nontrivial $C_p$-actions, and for other infinite families, we obtain restrictions on the possible dimensions of the fixed points of such actions if they exist. Finally, we show that almost all exotic spheres detected by any ``$v_n$-periodic family" (for instance, exotic spheres detected by Greek letter families from chromatic homotopy theory) admit smooth nontrivial $C_p$-actions. 
\end{abstract}

\title{Exotic representation spheres}

\author{Nicholas J. Kuhn}\address{Department of Mathematics, University of Virginia, Charlottesville, VA, U.S.A.}\email{\href{mailto:njk4x@virginia.edu}{njk4x@virginia.edu}}
\author{J.D. Quigley}%\address{Department of Mathematics, University of Virginia, Charlottesville, VA, U.S.A.}
\email{\href{mailto:mbp6pj@virginia.edu}{mbp6pj@virginia.edu}}
\author{Oliver H. Wang}
%\address{Department of Mathematics, University of Virginia, Charlottesville, VA, U.S.A.}
\email{\href{mailto:dfh3fs@virginia.edu}{dfh3fs@virginia.edu}}

\maketitle

\tableofcontents

\section{Introduction and main results}

The study of smooth group actions on exotic spheres has a long and distinguished history. In \cite{HHProblems}, W.-C. and W.-Y. Hsiang asked if every exotic sphere admits a smooth faithful $S^1$-action. There is a beautiful body of classical results around this question \cite{MontgomeryYang,Bredon67, Bru69,Bru71,Bur72,Lev73,Wan74}, but half a century later, it is still open. 

In this paper we study a related problem which is also open.  Let $C_p$ be the cyclic group of order $p$, where $p$ is an odd prime. For $n\ge 5$, let $\Theta_n$ denote the abelian group of oriented diffeomorphism classes of homotopy $n$-spheres under connect sum, proved to be finite by Kervaire and Milnor  \cite{KM63}.\\

\noindent{\bf Problem} Does every $\Sigma \in \Theta_n$ admit a smooth faithful $C_p$-action?  \\

We will assume that our action is not free so that the space of fixed points $\Sigma^{C_p}$ is a nonempty smooth submanifold.  In that case, if $x$ is fixed by the action, the tangent space $T_x\Sigma$ will be a real representation of $C_p$ of even codimension.  

A more refined version of our problem then goes as follows. \\

\noindent{\bf Problem: refinement \#1} \  Given a pair $(\Sigma, V)$, with $\Sigma \in \Theta_n$ and $V$ an $n$-dimensional representation of $C_p$, does there exist a smooth $C_p$-action on $\Sigma$ with fixed point $x$ and isotropy representation $T_x\Sigma$ isomorphic to $V$? \\

The answer to this refined problem is ``yes" if $\Sigma$ is the standard $n$-sphere $S^n$: if $V$ is any $n$-dimensional representation of $C_p$, its one-point compactification $S^V$ has a smooth $C_p$-action with the desired fixed point structure.
To see that this action smooth, one can regard $S^V$ as the unit sphere of $V\oplus\R$.
This suggests a second refinement of our problem. \\

\noindent{\bf Problem: refinement \#2} \   Given a pair $(\Sigma, V)$, with $\Sigma \in \Theta_n$ and $V$ an $n$-dimensional representation of $C_p$, does there exist a smooth $C_p$-action on $\Sigma$ so that $\Sigma$ is equivariantly homeomorphic to $S^V$? \\

Under hypotheses on the dimension of the fixed point set, we have theorems that relate these problems to problems in $p$-local $C_p$-equivariant stable homotopy theory.  We then translate these questions into questions in $p$-local nonequivariant stable homotopy theory, where interesting calculations can be done.  

We explain why one can reduce to the $p$-local setting. 

%A straightforward geometric argument shows the following.

\begin{prop}\label{prop: lee}
    Suppose $\Sigma=p\Sigma'$ for some $\Sigma'\in\Theta_n$.
    Let $V$ be a nontrivial $n$-dimensional $C_p$-representation.
    Then there is a smooth $C_p$-action on $\Sigma$ and an orientation preserving equivariant homeomorphism $\Sigma\cong S^V$.
    Moreover, the isotropy representation at a fixed point of $\Sigma$ is $V$.
\end{prop}

\begin{figure}
    \includegraphics[scale=.4,trim=500 375 500 175]{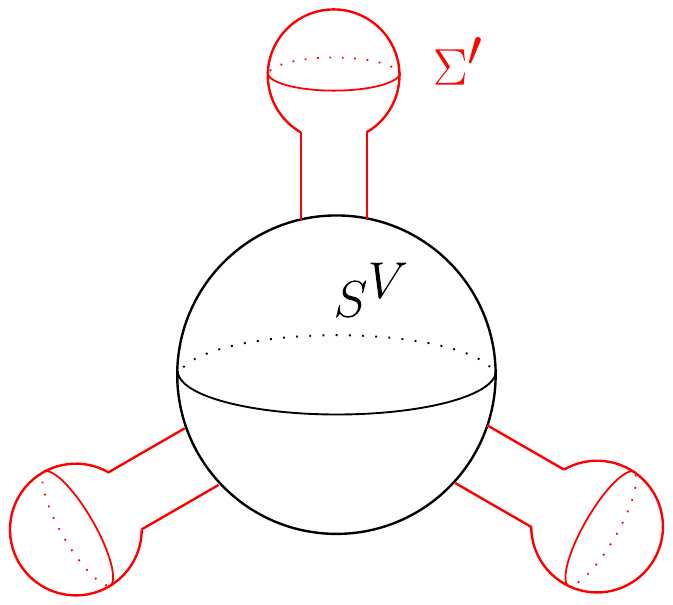}
    \caption{\label{figure: lee} A $C_3$-action on $\Sigma=3\Sigma'$.}
\end{figure}

The proof is simple (compare with \cite{Lee68}): $\Sigma$ may be obtained by taking an equivariant connected sum of $C_p \times \Sigma'$ with $S^V$ along a free orbit. See Figure \ref{figure: lee} for the case $p=3$.
Note that, to obtain $\Sigma$ this way, we use the fact that the action is orientation preserving.

By taking equivariant connect sums at fixed points and using Proposition \ref{prop: lee}, it follows that $\Sigma$ has a smooth $C_p$-action with isotropy representation $V$ at a fixed point if and only if every element of the coset $\Sigma+p\Theta_n$ does as well.  As $\Theta_n/p$ is a quotient of $(\Theta_n)_{(p)}$, we may restrict our attention to $p$-localizations.

To connect our geometric problems to stable homotopy, we will use the two homomorphisms
\[
\begin{tikzcd}
(\Theta_n)_{(p)} \arrow[r,twoheadrightarrow,"PT_p"] & (\coker J_n)_{(p)} & \arrow[l,twoheadrightarrow,swap," "] \pi_n(S^0)_{(p)}
\end{tikzcd}
\]
where $\pi_n(S^0)$ is the $n$th homotopy group of the sphere spectrum, $J_n : \pi_n(O) \to \pi_n(S^0)$ is the stable $J$-homomorphism in degree $n$, and $PT_p$ is induced by the Pontryagin--Thom construction. Given $x \in \pi_n(S^0)$, we will write $[x]$ for its image in $\coker J_n$. The work of Kervaire and Milnor \cite{KM63} shows that the map $PT_p$ is a surjection when $p$ is odd, and, indeed, is an isomorphism unless $n \equiv 3 \mod 4$. 

\subsection{The main theorems in equivariant formulation}

If $V$ is a representation of $C_p$, we let $\pi_V^{C_p}(S^0)$ denote the group of homotopy classes of equivariant stable maps from $S^V$ to the $C_p$-equivariant sphere spectrum $S^0$. A choice of linear isomorphism $V \simeq \mathbb R^n$ allows us to define a forgetful map
$$\op{res}_V: \pi_V^{C_p}(S^0) \rightarrow \pi_{n}(S^0).$$
Up to sign, this is independent of the choice of linear isomorphism.

\begin{ThmAlpha}[Obstruction Theorem]\label{thm: obstructing actions2}
Suppose $\Sigma \in \Theta_n$ admits a smooth $C_p$-action with fixed set of dimension not equal to 2. Let $V$ denote the isotropy representation of a fixed point. If $x \in \pi_n(S^0)_{(p)}$ satisfies $PT_p(\Sigma) = [x]$, then $x$ is in the image of $\op{res_V}$.
If $p\equiv 3,5$ mod $8$ then the result also holds when the fixed set is $2$-dimensional.
\end{ThmAlpha}

The next theorem, a converse of sorts to the previous one, needs a stronger hypothesis on the dimension of the fixed points.  Call a $C_p$-representation $V$ {\bf topologically stable} if $4 < 2 |V^{C_p}| < | V |- 1$, where $|W|$ denotes the dimension of $W$. If $V$ is $n$-dimensional with fixed points of codimension $2k$, this condition rewrites as
$$ \frac{n}{2} + \frac{1}{2} < 2k < n-2.$$

\begin{ThmAlpha}[Realization Theorem]\label{thm: detection by stable homotopy2}
Let $V$ be an $n$-dimensional topologically stable $C_p$-representation, and suppose $x \in \pi_n(S^0)_{(p)}$ is in the image of $\op{res_V}$. If $\Sigma \in \Theta_n$ satisfies $PT_p(\Sigma) = [x]$, then $\Sigma$ has a smooth $C_p$-action so that it is equivariantly homeomorphic to $S^V$.
\end{ThmAlpha}

\begin{remark}[{Compare with \cite[Pg. 3636]{SW22}}]\label{rmk:SW} 
Fixing a generator of $C_p$, let $\lambda^d$ be the 1-dimensional complex representation where this generator acts by multiplication by $e^{2d\pi i/p}$.  The map $z \mapsto z^d$ induces an equivariant map $S^{\lambda} \rightarrow S^{\lambda^d}$ which will be a $p$-local equivalence if $(d,p)=1$.

Any $n$-dimensional real $C_p$ representation $V$ will be the direct sum of trivial representations and $\lambda^d$'s with $1 \leq d \leq (p-1)/2$.  It follows that the codimension of $V^{C_p}$ in $V$ will be $2k$ for some $k$, and, in that case, $S^V$ will be $p$-locally equivariantly equivalent to $\Sigma^{n-2k}S^{k\lambda}$.
Thus the image of $\op{res_V}: \pi_V^{C_p}(S^0)_{(p)} \rightarrow \pi_{n}(S^0)_{(p)}$ depends only on the dimension of $V^{C_p}$. 
\end{remark}

%Our goal is to find conditions on an element $\alpha \in \pi_n(S^0)_{(p)}$ which determine when a homotopy sphere $\Sigma$ satisfying $PT_p(\Sigma) = [\alpha] \in (\coker J_n)_{(p)}$ admits a $C_p$-action with fixed points of a given dimension. 

%To state our main theorems, we need to introduce some notation and maps related to lens spaces. This will be explained in more detail in Section \ref{Sec:Reform}. 

\subsection{Nonequivariant formulations}

To make computational use of Theorem \ref{thm: obstructing actions2} and Theorem \ref{thm: detection by stable homotopy2}, we describe how to understand the map
$$\op{res}_V: \pi_V^{C_p}(S^0) \rightarrow \pi_{n}(S^0)$$
in nonequivariant terms.

We will need certain spectra and maps related to lens spaces, which we explain in detail in Section \ref{Sec:Reform}. Given $k \in \mathbb Z$, we let $L_{2k}^\infty$ be the Thom spectrum $Th(k\lambda)$, where $\lambda$ is the pullback of the canonical complex line bundle over $BS^1$ along the map $BC_p \to BS^1$ induced by the inclusion $C_p \hookrightarrow S^1$. 
The spectrum $L_{2k}^\infty$ has a bottom cell map $i_{2k}: S^{2k} \to L_{2k}$ and a transfer map
$t_{2k}: L_{2k}^\infty \to S^{2k}$.

For $k>0$, there is also a map $u_{-2k} : S^{-1} \to L_{-2k}^\infty$
which is nonzero in mod $p$ homology. Letting $\bar{L}_{-2k}^\infty$ be the cofiber of $u_{-2k}$, the map $t_{-2k}$ factors through $\bar{L}_{-2k}^\infty$ as follows: 
\[
\begin{tikzcd}
L_{-2k}^\infty \arrow{rr} \arrow[swap,dr,"t_{-2k}"] & & \bar{L}_{-2k}^\infty \arrow{dl}{\bar{t}_{-2k}} \\
& S^{-2k}.
\end{tikzcd}
\]

\begin{ThmAlpha}\label{equi nonequi thm}  Let $V$ be an $n$-dimensional $C_p$-representation with fixed points of codimension $2k$.  There are isomorphisms $\pi_V^{C_p}(S^0) \simeq [S^{n-2k}, \bar L_{-2k}^\infty] \simeq [L_{2k}^\infty, S^{2k-n}]$
such that the diagram
\begin{equation*}
\SelectTips{cm}{}
\xymatrix{
\pi_V^{C_p}(S^0)  \ar[rr]^{\res_V} \ar[d]^{\wr} && \pi_n(S^0) \ar@{=}[d]\\
[S^{n-2k}, \bar L_{-2k}^\infty]  \ar[rr]^-{\bar{t}_{-2k*}} \ar[d]^{\wr} && [S^{n-2k}, S^{-2k}] \ar@{=}[d] \\ 
[L_{2k}^\infty, S^{2k-n}] \ar[rr]^-{i_{2k}^*} && [S^{2k}, S^{2k-n}] \\ }
\end{equation*}
commutes.
\end{ThmAlpha}

The theorem will be proved in Section \ref{Sec:Reform}, but is mostly in the literature. 

The argument that there is an isomorphism $\pi_V^{C_p}(S^0) \xrightarrow{\sim} [L_{2k}^\infty, S^{2k-n}]$ making the outer square in the diagram commute appears (when $p=3$) as \cite[Prop. 3.2]{HZ25}.  The short proof uses the Segal conjecture for $C_p$, though the construction of the map making the square commute does not.

The isomorphism $[S^{n-2k}, \bar L_{-2k}^\infty] \simeq [L_{2k}^\infty, S^{2k-n}]$ making the bottom square in the diagram commute is a consequence of the identification of the $S$-dual of $L_{2k}^\infty$ as $\bar L_{-2k}^\infty$, again using the Segal conjecture. The $p=2$ version of this appears as \cite[Thm. 3.4(1)]{Kuh94} and the proof there generalizes.

Finally, we give a `Segal conjecture free' proof of the isomorphism $\pi_V^{C_p}(S^0) \simeq [S^{n-2k}, \bar L_{-2k}^\infty]$ making the top diagram commute using the isotropy separation cofibration sequence for  $C_p$-equivariant stable homotopy.

\begin{cor}\label{cor:unfold} Let $x \in \pi_n(S^0)$ and let $V$ be an $n$-dimensional $C_p$-representation with fixed points of codimension $2k$.  The following three statements are equivalent.

{\bf (1)} $x$ is in the image of $\res_V: \pi_V^{C_p}(S^0) \rightarrow \pi_n(S^0)$.

{\bf (2)} There exists a lift $\SelectTips{cm}{}
\xymatrix{
 & S^{n-2k} \ar[d]^{x} \ar@{.>}[dl]\\
\bar L_{-2k}^\infty  \ar[r]^{\bar{t}_{-2k}} & S^{-2k}. }$

{\bf (3)} There exists an extension $\SelectTips{cm}{}
\xymatrix{
 S^{2k} \ar[r]^{i_{2k}} \ar[d]^{x} & L_{2k}^\infty \ar@{.>}[dl] \\
S^{2k-n}. &  }$
    
\end{cor}
We note that from our discussion above, the equivalence (1) $\Leftrightarrow$ (2) and the implication (1) $\Rightarrow$ (3) do not use the Segal conjecture.

This corollary affords us two equivalent formulations of both Theorems A and B.  For the purposes of applications and comparison to the literature, we record these.

\begin{ThmAlpha}[Obstruction Theorem: nonequivariant version]\label{thm: obstructing actions}
Suppose $\Sigma \in \Theta_n$ admits a smooth $C_p$-action with fixed set of dimension not equal to 2. Let $V$ denote the isotropy representation of a fixed point, with fixed set of codimension $2k$. If $x \in \pi_n(S^0)_{(p)}$ satisfies $PT_p(\Sigma) = [x]$, then both of the following conditions hold. 

{\bf (1)} There exists an extension $\SelectTips{cm}{}
\xymatrix{
 S^{2k} \ar[r]^{i_{2k}} \ar[d]^-{x} & L_{2k}^\infty \ar@{.>}[dl] \\
S^{2k-n} &  }$.

{\bf (2)} There exists a lift $\SelectTips{cm}{}
\xymatrix{
 & S^{n-2k} \ar[d]^{x} \ar@{.>}[dl]\\
\bar L_{-2k}^\infty  \ar[r]^{\bar{t}_{-2k}} & S^{-2k}. }$

If $p\equiv 3,5$ mod $8$ then the result also holds when the fixed set is $2$-dimensional.
\end{ThmAlpha}

\begin{ThmAlpha}[Realization Theorem: nonequivariant version]\label{thm: detection by stable homotopy}
Let $V$ be an $n$-dimensional topologically stable $C_p$-representation with fixed points of codimension $2k$, and suppose $x \in \pi_n(S^0)_{(p)}$ satisfies either of the conditions

{\bf (1)} there exists an extension $\SelectTips{cm}{}
\xymatrix{
 S^{2k} \ar[r]^{i_{2k}} \ar[d]^-{x} & L_{2k}^\infty \ar@{.>}[dl] \\
S^{2k-n} &  }$,

{\bf (2)} there exists a lift $\SelectTips{cm}{}
\xymatrix{
 & S^{n-2k} \ar[d]^{x} \ar@{.>}[dl]\\
\bar L_{-2k}^\infty  \ar[r]^{\bar{t}_{-2k}} & S^{-2k}. }$

Then any $\Sigma \in \Theta_n$ satisfying $PT_p(\Sigma) = [x]$ has a smooth $C_p$-action so that it is equivariantly homeomorphic to $S^V$.
\end{ThmAlpha}

\begin{remark}[Comparison with the work of Schultz]

In the 1970's Reinhard Schultz developed a rich theory for studying smooth actions of $S^1$ and $C_p$ using stable homotopy theory \cite{Sch75,SchultzUltrasemifree,Sch83}. 

In particular, a careful reading of \cite[Prop.(4.3) and Cor.(4.4)]{Sch75} reveals that Schultz has proved a version of our Theorem \ref{thm: obstructing actions}, namely that under the hypotheses of our theorem, he shows that there exists an extension of maps of spaces $\SelectTips{cm}{}
\xymatrix{
 S^{n} \ar[r]^-{i_{2k}} \ar[d]^{x} & \Sigma^{n-2k}L_{2k}^\infty \ar@{.>}[dl] \\
F/O &  }$.  Recalling that the stable homotopy groups $\pi_*(S^0)$ are isomorphic to $\pi_*(F)$, one sees that we show that there exists an extension 
$\SelectTips{cm}{}
\xymatrix{
 S^{n} \ar[r]^-{i_{2k}} \ar[d]^{x} & \Sigma^{n-2k}L_{2k}^\infty \ar@{.>}[dl] \\
F &  }$, so that our theorem is modestly stronger.  Our applications of Theorem \ref{thm: obstructing actions} are similar to his, and indeed overlap with them.

In the later paper \cite[\S 4]{SchultzSmallGroups} Schultz announced some sufficient conditions for an exotic sphere to have a nontrivial $C_p$-action that resemble the hypotheses of our Theorem \ref{thm: detection by stable homotopy}.  His statements are a little vague  and details were never published.  We do note though that he understood that applications of this might involve results `resembling the Kahn-Priddy theorem in some way'.  We will see that his instincts were on target.
\end{remark}

\subsection{Applications}

Section \ref{Sec:Appl} contains many applications of our main theorems. We will only highlight a few here. 

\subsubsection{Exhaustive low-dimensional results}

Hou and Zhang \cite{HZ25} recently computed the $C_3$-equivariant stable homotopy groups of spheres in a range. Using their computations, we completely determine which dimensions of fixed sets can be realized for $C_3$-actions on exotic spheres up to dimension $20$. 

For larger primes, we do not obtain a complete classification of possible fixed set dimensions, but we substantially increase the range of dimensions for which actions are known to exist. Using Proposition \ref{prop: lee} and geometric models for bp-spheres, it is easy to see that every exotic sphere of dimension less than $2p^2-2p-2$ admits a nontrivial $C_p$-action. Results of Schultz \cite{Sch73} and unpublished results of Brumfiel \cite{Bru69} can be used to show that every exotic sphere of dimension less than $4p^2-2p-4$ admits a smooth nontrivial $C_p$-action. We make the following improvement, the proof of which appears in Section \ref{SS:Mult}. 

\begin{ThmAlpha}\label{thm: low dims}
    Let $p \geq 5$ be a prime. Every exotic sphere of dimension less than $2p^3-2p^2+2p-5$ admits a smooth nontrivial $C_p$-action. 
\end{ThmAlpha}

\subsubsection{Actions and structure in the stable homotopy groups of spheres}

Let $\Sigma$ be an exotic $n$-sphere with $PT_p(\Sigma) = [x] \in \coker(J_n)_{(p)}$. Proposition \ref{prop: lee} implies that if $p | x$, then there are many interesting smooth $C_p$-actions on $\Sigma$. As applications of our main theorems, we obtain results in this spirit involving products with other elements in the stable stems. 

Recall the element $\alpha_1 \in \pi_{2p-3}(S^0)_{(p)}$. We prove the following using Theorems \ref{thm: obstructing actions} and \ref{thm: detection by stable homotopy}:
\begin{itemize}
    \item (Theorem \ref{thm:schultz-codim-res}) If $\alpha_1 \cdot x$ is not divisible by $p$, then the fixed points of any smooth $C_p$-action on $\Sigma$ must have dimension $2$ or have codimension divisible by $2p$. 
    \item (Theorem \ref{thm: alpha action}) If $\alpha_1 | x$, then $\Sigma$ admits a smooth nontrivial $C_p$-action. 
    \item (Theorem \ref{thm:alpha action 2} If $x \in \langle \alpha_1, \alpha_1, y \rangle$ for some $y \in \pi_{n-4p+5}(S^0)_{(p)}$ satisfying certain hypotheses, then $\Sigma$ admits a smooth nontrivial $C_p$-action. 
\end{itemize}
The first item is closely related to a theorem of Schultz \cite[Thm. 4.18]{Sch75}. 

The realization results above suggest that if $x$ is decomposable in $\pi_*(S^0)$, then $\Sigma$ admits a smooth nontrivial $C_p$-action. The Mahowald invariant \cite{MR93} is another construction which expresses an element in the stable stems in terms of some lower-dimensional element. Using Theorem \ref{thm: detection by stable homotopy2}, we prove that if $x$ is the Mahowald invariant of some element $y$ with $|x|-|y|$ even, then $\Sigma$ admits a smooth nontrivial $C_p$-action (Theorem \ref{thm:MI}). This generalizes a result of Stolz concerning $C_2$-actions \cite{Sto88} to $C_p$-actions with $p$ odd. 

\subsubsection{Asymptotic existence of actions}

Many elements of $\pi_*(S^0)_{(p)}$ fit into infinite, periodic collections called \emph{$v_n$-families} (Definition \ref{Def:vnFamily}). Classical examples include the primary $\alpha$-family $\{\alpha_t\}_{t \geq 1}$ detected by the $J$-homomorphism, the primary $\beta$-family (Example \ref{exm:beta_t}), and the primary $\gamma$-family of Miller--Ravenel--Wilson \cite{MRW77}. 

If an exotic sphere $\Sigma$ has $PT_p(\Sigma)$ represented by an element of the $\alpha$-family, then $\Sigma$ is a bp-sphere and admits many interesting smooth $C_p$-actions. We show in Section \ref{SS:beta_t} that if $PT_p(\Sigma)$ is represented by any element of the primary $\beta$-family, then $\Sigma$ admits a smooth nontrivial $C_p$-action. 

By making strong use of the Kahn--Priddy theorem (Theorem \ref{thm:vN}) together with James periodicity (Proposition \ref{prop:JamesPeriodicity}), we are able to show that Theorem \ref{thm: detection by stable homotopy} applies asymptotically in any $v_n$-family, leading to the following result. 

 \begin{ThmAlpha}[Asymptotic Action Theorem]\label{thm: asymptotic}
Let $\{\Sigma_m\}_{m \geq 1}$ be a family of exotic spheres whose $p$-local Pontryagin--Thom invariants are represented by a  $v_n$-family in $\pi_*(S^0)_{(p)}$. Then there exists $M \geq 1$ such that $\Sigma_m$ admits a smooth nontrivial $C_p$-action for all $m \geq M$. 
 \end{ThmAlpha}

\subsection{Remarks on Theorems \ref{thm: obstructing actions2} and \ref{thm: detection by stable homotopy2}}

\subsubsection{On the proofs}

The proofs of Theorems \ref{thm: obstructing actions2} and \ref{thm: detection by stable homotopy2} are given in Sections \ref{sec: obstructing} and \ref{sec: realizing}, respectively. Both proofs rely on Lashof and Rothenberg's theory of equivariant smoothing \cite{LR78} and Lashof's work on stable equivariant smoothing \cite{Lashof}, which provide equivariant analogues of the work of Kervaire and Milnor referenced above. Crucially, the product structure theorem of Kirby and Siebenmann \cite{KirbySiebenmann} fails equivariantly, so one needs to be careful in translating homotopy theoretic statements to geometric statements using this framework.
For this, we appeal to Madsen and Rothenberg's work \cite{MadsenRothenbergAut, MadsenRothenberg2}. The necessary background from equivariant geometric topology is reviewed in Section \ref{Sec:Geom}. We refer to the remarks at the beginnings of Sections \ref{sec: obstructing} and \ref{sec: realizing} for outlines of the proofs of the main theorems.

\subsubsection{On the hypotheses}

In Theorem \ref{thm: obstructing actions2}, we require $p$ to be odd since the proof makes use of the fact that $KO$ has no $p$-torsion.

We use Smith theory in the proof so the result would not generalize to groups of the form $C_{pq}$ for $p\neq q$.
However, we expect our methods could be used to obstruct $C_{p^n}$-actions.

In \cite{SchultzExotic}, Schultz uses work of Ewing \cite{Ewing} to show that there are $C_p$-actions on $S^n$, for $n$ sufficiently large, whose fixed set is $S^2$ and such that the normal bundle to the fixed set admits an eigenbundle decomposition into complex vector bundles with nontrivial Chern classes.
This behavior can only occur for some $p$ and when the fixed set is $2$-dimensional and this is the underlying phenomenon responsible for the assumption in Theorem \ref{thm: obstructing actions2} that the fixed set is not $2$-dimensional.
This situation does not occur when $p\equiv 3$ or $5$ modulo $8$ but it does occur when $p\equiv 7$.

The assumption on the fixed set in Theorem \ref{thm: obstructing actions2} is not needed at all if we were to consider the restriction map $\pi_V^{C_p}(F/O)_{(p)}\to\pi_{|V|}(F/O)_{(p)}$ instead of the map on stable stems (see Corollary \ref{cor: detection by F/O}).
Making this modification would allow Theorem \ref{thm: obstructing actions2} to be stronger but more difficult to state and apply.
We do not know whether the conclusion of Theorem \ref{thm: obstructing actions2} holds for all primes when the fixed set is $2$-dimensional.

In Theorem \ref{thm: detection by stable homotopy2}, we require $p$ to be odd for different reasons.
In \cite{MadsenRothenberg2}, Madsen--Rothenberg study equivariant $PL$-automorphism groups.
They consider the surgery exact sequence associated to lens spaces and study how the exact sequence behaves under stabilization.
The $L$-groups of $C_2$ behave differently than they do for $C_p$ when $p$ is odd, so the necessary results  do not carry over.
The inequality $2|V^{C_p}|<|V|-1$ is related to the connectivity of a stabilization map of these automorphism groups.

\subsection{Acknowledgments}

The authors thank Tilman Bauer, Mark Behrens, Eva Belmont, Prasit Bhattacharya, Irina Bobkova,  Yueshi Hou, Reinhard Schultz, XiaoLin Danny Shi, Lucas Williams, and Shangjie Zhang for helpful discussions. The second author thanks the Simons Laufer Mathematical Sciences Institute for providing a pleasant environment for completing work on this paper. The authors were supported by NSF grants DMS-1839968, DMS-2414922, and DMS-2441241. 

\subsection{AI Disclosure}

AI was used in the late stages of writing to help find references. 

\section{Equivariant geometric topology}\label{Sec:Geom}

Our first goal is to use Lashof and Rothenberg's equivariant smoothing theory \cite{LR78} and work by Madsen and Rothenberg \cite{MadsenRothenberg2}, \cite{MadsenRothenbergAut} to convert the question of whether a homotopy sphere admits a smooth $C_p$-action to a question about equivariant homotopy theory.
Our main results are Theorems \ref{thm: obstructing actions2} and \ref{thm: detection by stable homotopy2}, which are proven in the next two sections. In the current section, we recall some background from equivariant geometric topology. 

\subsection{Equivariant smoothing theory}

We begin by reviewing smoothing theory as presented in \cite[Essay IV]{KirbySiebenmann}.

\begin{definition}\label{def: smoothing}
    Let $M$ be a manifold.
    A \emph{smoothing} of $M$ is a homeomorphism $\phi:N\to M$ where $N$ is a smooth manifold.
    Two smoothings $\phi_i:N_i\to M$ are \emph{isotopic} if there is a diffeomorphism $\psi:N_1\to N_0$ and a homeomorphism
    \[
    F:N_0\times I\to M\times I
    \]
    such that $F(-,0)=\phi_0$ and $F(\psi(-),1)=\phi_1$.
    Let $\mc{S}(M)$ denote the set of isotopy classes of smoothings of $M$.    If $\eta$ is a smoothing of an open subset $U$ of $M$, then let $\mc{S}(M,\eta)$ denote the set of smoothings which restrict to $\eta$ on $U$.
    %We refer to \cite{KirbySiebenmann} for more details.
\end{definition}

Recall that the tangent microbundle of a topological manifold $M$ is the germ of the neighborhood of $M$ diagonally embedded in $M\times M$ \cite{MilnorMicrobundles}.
By Kister's Theorem \cite{Kister}, topological microbundles may be regarded as topological bundles with fiber $\R^n$.
Let $TOP(n)$ denote the topological group of homeomorphisms of $\R^n$ which fix the origin.
We let $\tau:M\to BTOP(n)$ denote the classifying map of the tangent microbundle.
A linear reduction of a microbundle $E\to M$ is represented by a vector bundle $E'\to M$ and microbundle isomorphism $E'\to E$.
It is often the case that the same vector bundle may give rise to many different linear reductions of a microbundle. Kirby and Siebenmann proved the following theorem.

\begin{theorem}[{\cite[Essay V, Theorem 1.4]{KirbySiebenmann}}]\label{Thm:KS}
    If $M$ is a closed manifold of dimension  $n\neq4$, then the isotopy classes of smoothings of $M$ are in bijection with linear reductions of the tangent microbundle.
    In particular, isotopy classes of smoothings are in bijection with homotopy classes of lifts
    \begin{equation}\label{Eqn:Lifting}
    \begin{tikzcd}
    & & BO(n) \arrow{d} \\
    M \arrow[dashed,urr] \arrow{rr}{\tau} & & BTOP(n).
    \end{tikzcd}
    \end{equation}
\end{theorem}

Lashof and Rothenberg \cite{LR78} gave an equivariant version of Kirby and Siebenmann's theory.
Let $G$ be a compact Lie group.
A $G$-smoothing of a $G$-manifold $M$ is a $G$-homeomorphism $\phi:N\to M$ where $N$ is a smooth $G$-manifold.
An isotopy of $G$-smoothings may be defined as in the nonequivariant case, and we denote the set of isotopy classes of  $G$-smoothings by $\mc{S}_G(M)$ (or $\mc{S}_G(M,\eta)$ if we work relatively).

If $H$ is a subgroup of $G$ and $V$ is an $n$-dimensional $H$-representation, let $TOP_H(V)$ (resp. $O_H(V)$) denote the group of homeomorphisms (resp. orthogonal transformations) commuting with the action of $H$.
Let $BTOP_n$ (resp. $BO_n$) denote the $G$-space that classifies $n$-dimensional topological $G$-microbundles (resp. $n$-dimensional $G$-vector bundles).
The fixed points of these $G$-spaces satisfy
\[
BTOP_n^H\simeq\coprod_{V}BTOP_H(V), \hspace{1cm} BO_n^H\simeq \coprod_{V}BO_H(V),
\]
where the $V$ range over $n$-dimensional $H$-representations.
As in the classical setting, a locally smoothable $n$-dimensional $G$-manifold $M$ has an equivariant topological tangent microbundle which can be classified by an equivariant map $\tau:M\to BTOP_n$.
Moreover, Kister's Theorem holds in the equivariant setting \cite[p. 255]{LR78}.
Lashof and Rothenberg proved the following theorem. 

\begin{theorem}\label{thm: G-smoothing}
    Let $M$ be a locally smoothable, $n$-dimensional $G$-manifold such that $\dim M^H\neq4$ for all subgroups $H$.
    Then isotopy classes of $G$-smoothings of $M$ are in bijection with linear reductions of the equivariant topological tangent microbundle.
    In particular, isotopy classes of $G$-smoothings are in bijection with equivariant homotopy classes of lifts
    \[
    \begin{tikzcd}
    & & BO_n \arrow{d} \\
    M \arrow[dashed,urr] \arrow{rr}{\tau} & & BTOP_n.
    \end{tikzcd}
    \]
\end{theorem}

Note that the $G$-spaces $BTOP_n$ and $BO_n$ are not connected in the equivariant sense, i.e. the fixed sets are generally not connected, so it does not make sense to discuss a fiber.
As we are interested in $C_p$-actions on representation spheres, the situation of Theorem \ref{thm: G-smoothing} simplifies considerably.
If $S^V$ is a representation sphere with $V^{C_p}$ at least $1$-dimensional, then there is a bijection $\mc{S}_{C_p}(S^V)\cong \pi_V^{C_p}TOP(V)/O(V)$, where $TOP(V)/O(V)$ is defined to be the fiber of $BO(V)\to BTOP(V)$.
Moreover, this set has a group structure, and when $V^{C_p}$ is at least $2$-dimensional, then this is an abelian group.

\subsection{Stable smoothings}
A particularly useful theorem in the nonequivariant setting is the product structure theorem \cite[Essay I]{KirbySiebenmann} which states that, when $\dim M\ge5$, $\mc{S}(M)$ is in bijection with $\mc{S}(M\times\R)$.
Let $TOP$ be the increasing union of $TOP(n)$ and let $O$ denote the stable orthogonal group.
Let $TOP/O$ be the fiber of $BO\to BTOP$.
The product structure theorem implies that $\mc{S}(M)$ is in bijection with $[M,TOP/O]$ when $M$ has a smooth structure.
There are, in fact, many such bijections; each element $\eta$ of $\mc{S}(M)$ determines a preferred bijection sending $\eta$ to the constant map.
Since $TOP/O$ is an infinite loop space, $[M,TOP/O]$ is an abelian group and, when $M=S^n$, the bijection determined by the standard smooth structure identifies $\pi_nTOP/O$ with $\Theta_n$.
Moreover, $TOP/O$ admits a map to $F/O$, where $F$ is obtained by stabilizing the space of self-homotopy equivalences of the sphere.
The homotopy groups of $F$ are precisely the stable homotopy groups of spheres so the product structure theorem allows us to study homotopy spheres using the stable stems.

%One would like abelian group structures in the equivariant setting as well.
%In order for the equivariant connect sum to be well-defined, one needs to orient the isotropy representations (i.e. to consider them as complex representations rather than real representations).
%A more serious issue in obtaining an abelian group structure is the lack of inverses.
%Recall that inverses in $\Theta_n$ exist because $h$-cobordisms of homotopy spheres are necessarily products.
%Equivariantly, the Whitehead group of $G$ can be used to construct nontrivial smooth, equivariant $h$-cobordisms.

To study equivariant smoothings using equivariant stable homotopy theory, we may compare $\mc{S}_{C_p}(S^V)=\pi_V^{C_p}TOP(V)/O(V)$ to the group $\pi_V^{C_p} TOP/O$ where $TOP$, $O$, and $TOP/O$ are constructed as $C_p$-spaces by stabilizing over representations.
In order to do this, we need the following definition.
\begin{definition}\label{def: stable smoothing}
    Let $M$ be a $G$-manifold.
    A \emph{stable $G$-smoothing} of $M$ is an equivariant homeomorphism $\phi:N\to M\times W$ where $N$ is a smooth $G$-manifold and $W$ is a $G$-representation.
    Two stable $G$-smoothings $\phi_i:N_i\to M\times W_i$, $i=0,1$, are \emph{stably isotopic} if there are representations $U_i$ such that $\phi_i\times\op{id}_{U_i}:N_i\times U_i\to M\times W_i\times U_i$ are isotopic.
    Let $\mc{S}_G^{st}(M)$ denote the set of stable isotopy classes of stable $G$-smoothings of $M$.
\end{definition}
It follows from \cite{Lashof} that $\mc{S}_G^{st}(M)$ is in bijection with $[M,TOP/O]^G$.
There is a function $\mc{S}_G(V)\to\mc{S}_G^{st}(S^V)$ defined by sending a smoothing to the corresponding stable smoothing, but this is usually not a bijection (see \cite{WangChern}, \cite{WangWhitehead}).
Rationally, the groups $\mc{S}^{st}_{C_p}(S^V)$ were computed in \cite{WangStable}; unlike the nonequivariant case, these groups are generally not finite.

There is a fiber sequence
\[
TOP/O\to F/O\to F/TOP
\]
from which one can recover the Kervaire--Milnor sequence \cite{KM63}.
Equivariantly, there is a similar fiber sequence where $F$ is defined by stabilizing representation spheres.
The equivariant homotopy groups $\pi_V^{C_p}F$ are the subset of the $RO(C_p)$-graded homotopy groups of the $C_p$-equivariant sphere spectrum $\pi_V^{C_p}(S^0)$ which are graded by representations (as opposed to virtual representations).

Suppose $x\in \pi_n(S^0)$ maps to an element $[x]\in \op{coker}J_n$.
Suppose $\Sigma$ is a homotopy sphere whose Pontryagin--Thom invariant is $[x]\in \op{coker}J_n$.
Let $\op{res}:\pi_{V}^{C_p}(S^0)\to\pi_{|V|}(S^0)$ denote the map obtained by restricting to the trivial group.\footnote{This map depends on a choice of identification $S^V \cong S^n$, with the possible images differing by a sign. Since the source and target are always groups, this ambiguity will not affect any of our arguments.}
We will use equivariant smoothing theory to relate the existence of a $C_p$-action on $\Sigma$ to the existence of an element mapping to $x$ under $\op{res}$.

\subsection{Exotic normal bundles}
One subtle but important detail in the study of group actions on smooth manifolds is the normal bundle of the fixed set.
Recall that the nontrivial irreducible real representations of $C_p$ are given by $\C$ with a generator of $C_p$ acting via a root of unity.
A root of unity and its conjugate determine isomorphic real representations so there are $\frac{p-1}{2}$ irreducible representations.
Thus the normal bundles of the fixed set is classified by the product $BU^{\times\frac{p-1}{2}}$ and we may study its Chern classes. 
In \cite{SchultzExotic}, Schultz shows that there are spheres with smooth $C_p$-actions which are equivariantly homeomorphic to representation spheres but whose fixed set has a normal bundle with nontrivial Chern classes.
Ewing \cite[Theorem 1.1]{Ewing} shows that if $C_p$ acts smoothly on a homotopy sphere, then the only situation in which these exotic normal bundles may appear is when the fixed set is $2$-dimensional.
Ewing's result is derived by analyzing the coefficients appearing in the Atiyah--Singer $G$-signature formula and can be adapted to the study of topologically stably trivial $C_p$-vector bundles.

Let $O_{C_p}\subseteq O$ denote the stable orthogonal transformations commuting with the $C_p$-action, and similarly, let $TOP_{C_p}\subseteq TOP$ denote the stable homeomorphisms commuting with the $C_p$-action.
The following technical result will be important for dealing with equivariant orthogonal groups.

\begin{prop}\label{prop: chern class vanish}
    Let $V$ be a representation with no trivial summands and let $E$ be a $C_p$-vector bundle over $S^m$ with fiber $V$.
    If $m\neq 2$ and the classifying map of $E$ is in the kernel of $\pi_mBO_{C_p}(V)\to\pi_m BTOP_{C_p}$, then the Chern classes of $E$ are trivial.

    If $p\equiv 3,5$ mod $8$ then the result also holds for $m=2$.
\end{prop}
\begin{proof}
This follows from \cite[Corollary 3.3]{WangStable}. 
\end{proof}

\section{Obstructing actions}\label{sec: obstructing}
In this section, we prove Theorem \ref{thm: obstructing actions2} which states that the Pontryagin--Thom invariant of a homotopy sphere $\Sigma$ can be detected using the equivariant stable stems when $\Sigma$ has a smooth nontrivial $C_p$-action.
The proof has two steps.
First, we show that $\Sigma$ is detected by $\pi_V^{C_p}TOP/O$ for an appropriate representation $V$, from which it follows that the Pontryagin--Thom invariant of $\Sigma$ is detected by an element of $\pi_V^{C_p}F/O$.
The second step is to show that, after pulling back the Pontryagin--Thom invariant to $\pi_{|V|}F\cong\pi_{|V|}(S^0)$, the resulting element is in the image of the restriction from $\pi_V^{C_p}F\cong\pi_V^{C_p}(S^0)$.

\subsection{Detection by $TOP/O$}

We say that a continuous $G$-equivariant map $f:M\to N$ is an equivariant $p$-local homology equivalence if the restrictions to fixed sets $f^H:M^H\to N^H$ induce isomorphisms on $p$-local homology for all subgroups $H\le G$.
The lemma below is used to show that actions on homotopy spheres can be detected by equivariant smoothings of representation spheres.

\begin{lemma}\label{lem: detection by stable smoothing}
Suppose $N$ and $M$ are smooth manifolds with $\dim N=\dim M\ge5$.
Suppose both $N$ and $M$ have smooth $C_p$-actions and that there is a continuous $C_p$-equivariant map $f:M\to N$ such that the following hold:
\begin{enumerate}
\item $f$ is an equivariant $p$-local homology equivalence;
\item $f$ is compatible with the nonequivariant stable tangent bundles (i.e. $f^*TN\cong TM$ stably);
\item $f$ is nonequivariantly homotopic to a homeomorphism $\psi: M \to N$.
\end{enumerate}
Let $[\phii:X\to N]\in\mc{S}^{st}_{C_p}(N)$ be a stable $C_p$-smoothing of $N$.
Then $[\psi^{-1}\circ\phii:X\to M]$ is in the image of the restriction
\[
\mc{S}^{st}_{C_p}(M)_{(p)}\cong[M,TOP/O]^{C_p}_{(p)}\to[M,TOP/O]_{(p)}\cong\mc{S}(M)_{(p)}.
\]
In particular, $[\psi^{-1}:N\to M]$ is in the image of the restriction.
\end{lemma}
\begin{proof}
Let $E\to M$ denote a $C_p$-vector bundle which is stably $f^*[TN]-[TM]$, so the tangent bundle of $E$ is given stably by $f^*[TN]$.
There is the following diagram of pointed sets
\[
\begin{tikzpicture}[scale=2]
\node (A) at (0,1) {$\mc{S}^{st}_{C_p}(N)$};\node (B) at (2,1) {$[N,TOP/O]^{C_p}$};\node (C) at (4,1) {$[E,TOP/O]^{C_p}$};\node (D) at (6,1) {$\mc{S}^{st}_{C_p}(E)$};
\node (E) at (0,0) {$\mc{S}(N)$};\node (F) at (2,0) {$[N,TOP/O]$};\node (G) at (4,0) {$[E,TOP/O]$};\node (H) at (6,0) {$\mc{S}(E)\cong\mc{S}(M)$};
\path[->] (A) edge node[above]{$\cong$} (B) (B) edge node[above]{$f^*$} (C) (D) edge node[above]{$\cong$} (C) (B) edge (F) (C) edge (G) (E) edge node[above]{$\cong$} (F) (F) edge node[above]{$f^*$} (G) (H) edge node[above]{$\cong$} (G);
\end{tikzpicture}
\]
where the basepoints of $\mc{S}^{st}_{C_p}(E)$ and $\mc{S}(E)$ do not necessarily correspond to the smooth structure coming from $M$.
The second hypothesis ensures that $E$ is trivial as a nonequivariant vector bundle.
In particular, it is a product $M\times\R^d$.
By the product structure theorem, $\mc{S}(E)$ is in bijection with $\mc{S}(M)$.
The basepoint of $\mc{S}(M)$ as a pointed set is the smoothing $\psi:N\to M$.
Using that the lower $f^*$ is an isomorphism, we obtain a bijection $\mc{S}(M)\to\mc{S}(N)$, which may be described explicitly as $[\phii:X\to M]\mapsto[\psi^{-1}\circ\phii:X\to N]$.
Since  $f$ was assumed to be an equivariant $p$-local homology equivalence, \cite[Theorem 9]{MayMcClureTriantafillou} implies that the upper $f^*$ becomes an isomorphism after localizing at $p$.
The result follows from a diagram chase.
\end{proof}

Recall that Smith theory implies that if $C_p$ acts on a sphere, then the fixed set must be a $p$-local homology sphere.
This provides many examples of $p$-local homology equivalences.

\begin{prop}\label{prop: detection by stable smoothings of S^V}
Suppose $\Sigma$ is a homotopy sphere with a $C_p$-action whose isotropy representation is $V$.
Then $\Sigma$ is in the image of the restriction map
\[
\pi_V^{C_p}(TOP/O)_{(p)}\to\pi_{|V|}(TOP/O)_{(p)}.
\]
\end{prop}
\begin{proof}
    Let $f:\Sigma\to S^V$ be the map that collapses everything outside an equivariant neighborhood of a fixed point.
    We check that $f$ satisfies the hypotheses of Lemma \ref{lem: detection by stable smoothing}.
    By Smith theory, $f$ is a $p$-local homology equivalence so the first condition is fulfilled. 
    Since homotopy spheres have stably trivial tangent bundles, the second condition follows immediately. 
    Since $f$ is nonequivariantly homotopic to the identity, the third condition is satisfied.
\end{proof}

By mapping to $F/O$, we obtain the following corollary.

\begin{cor}\label{cor: detection by F/O}
    Suppose $\Sigma$ is a homotopy sphere with a $C_p$-action whose isotropy representation is $V$.
    Then $PT_p(\Sigma)$ is in the image of the restriction
    \[
    \pi_V^{C_p}(F/O)_{(p)}\to\pi_{|V|}(F/O)_{(p)}.
    \]
\end{cor}

\subsection{Detection by $F$}
We now translate Corollary \ref{cor: detection by F/O} into a statement about the stable stems.
In the process of doing so, we lose some information when the fixed points are $2$-dimensional.

\begin{lemma}\label{lemma: K-theory of rep sphere}
    Let $p$ be an odd prime.
    Then $KO^*_{C_p}(S^V)$ is $p$-torsion free.
\end{lemma}

\begin{proof}
Note that the composition
\[
KO^*_{C_p}(S^V)\to K^*_{C_p}(S^V)\to KO^*_{C_p}(S^V)
\]
is multiplication by $2$ where the first map is complexification and the second map is forgetting the complex structure.
If $V$ is a complex representation, Bott periodicity implies $\widetilde{K}^*_{C_p}(S^V)\cong\widetilde{K}^*_{C_p}(*)$, which is torsion-free.
%Consider first the case where $V^{C_p}=0$.
%There is a cofiber sequence
%\[
%S(V)_+\to S^0\to S^V
%\]
%of pointed $C_p$-spaces where $S(V)$ denotes the unit sphere of the representation.
%Passing to equivariant $K$-theory, we have the following long exact sequence.
%\[
%\cdots \to\widetilde{KO}_{C_p}^{m-1}(S(V)_+)\to \widetilde{KO}_{C_p}^m(S^V)\to\widetilde{KO}_{C_p}^m(S^0)\to\widetilde{KO}_{C_p}^m(S(V)_+)\to\cdots
%\]
%There is no $p$-torsion in $\widetilde{KO}_{C_p}^m(S^0)$ and the map $\widetilde{KO}_{C_p}^m(S^0)\to \widetilde{KO}_{C_p}^m(S(V)_+)$ has cokernel $0$, $\Z/2$ or $\Z$ depending on $m$.
%Indeed, there is a factorization
%\[
%\begin{tikzcd}
%\widetilde{KO}^m_{C_p}(S^0)\arrow{r}\arrow{d}&\widetilde{KO}^m_{C_p}(S(V)_+)\arrow{d}{\cong}\\
%KO^m(BC_p)\arrow{r}&KO^m(S(V)/C_p)
%\end{tikzcd}
%\]
%obtained by taking Borel constructions.
%By considering the Atiyah--Hirzebruch spectral sequence, one sees that the cokernel of the bottom map is given by the top dimensional cohomology of the lens space $S(V)/C_p$ with coefficients in the appropriate $KO$ group.
%We may write $BC_p$ as the increasing union of finite dimensional lens spaces $L^n$ where one of the lens spaces is $S(V)/C_p$.
%By \cite[p. 5]{AtiyahSegalCompletion} the systems $KO^*(L^n)$ and $\widetilde{KO}_{C_p}^*(S^0)/I^n$ are pro-isomorphic.
%Since the left vertical map is completion at $I$, it follows that the cokernel of the composite is the cokernel of $KO^m(BC_p)\to KO^m(S(V)/C_p)$.
The general case  follows from suspending.
\end{proof}

We record another lemma about the equivariant $K$-theory of representation spheres which will be useful in the next section.
\begin{lemma}\label{lem: res KO}
    After inverting $2$, the restriction map
    \[
    KO_{C_p}^0(S^V)\to KO^0(S^{|V|})
    \]
    is surjective.
\end{lemma}
\begin{proof}
    It suffices to consider the case where $|V|$ is a multiple of $4$.
    In particular, we may assume $V$ is a complex representation. Consider the following diagram:
    \[
    \begin{tikzpicture}[scale=2]
        \node (A) at (0,1) {$KO^0_{C_p}(S^V)$};\node (B) at (2,1) {$K^0_{C_p}(S^V)$};\node (C) at (4,1) {$KO^0_{C_p}(S^V)$};
        \node (D) at (0,0) {$KO^0(S^{|V|})$};\node (E) at (2,0) {$K^0(S^{|V|})$};\node (F) at (4,0) {$KO^0(S^{|V|})$};
        \path[->] (A) edge (B) (B) edge (C) (A) edge (D) (B) edge (E) (C) edge (F) (D) edge (E) (E) edge (F);
    \end{tikzpicture}
    \]
    The middle vertical map is a surjection, which may be verified using the fact that Bott periodicity is compatible with the restriction map.
    The rows are multiplication by $2$ so the right horizontal maps are surjections after inverting $2$.
    The result follows by considering the right square.
    %We now verify that the composite $KO_{C_p}^0(S^V)\to K^0(S^{|V|})$ is a surjection after inverting $2$.
    %Given an element in $K^0(S^{|V|})$ we may pull it back to $[E]\in K^0_{C_p}(S^V)$.
    %Regarding $[E]$ as a real $C_p$-vector bundle, we obtain an element in $KO^0_{C_p}(S^V)$.
    %Using that $|V|$ is a multiple of $4$, it follows that that this vector bundle maps to twice the original element in $K^0(S^{|V|})$.
\end{proof}

\begin{prop}\label{prop: TOP/O->F/O rationally triv}
The map $\pi_V^{C_p}(TOP/O)_{(p)}\to \pi_V^{C_p}BO_{(p)}$ is trivial if the fixed set of $V$ is not $2$-dimensional.
If $p\equiv 3,5$ mod $8$ then the result also holds when the fixed set is $2$-dimensional.
\end{prop}
\begin{proof}
%As we assume the fixed set of $V$ is not $0$-dimensional, the groups $\pi_V^{C_p}F$ are rationally trivial \cite{GQ23}.
By Lemma \ref{lemma: K-theory of rep sphere}, $\pi_V^{C_p}BO$ has no odd torsion, so it suffices to show that the map
\[
\pi_V^{C_p}TOP/O\to\pi_V^{C_p}BO
\]
is rationally trivial.

Let $S^m=S^{V^{C_p}}$ and consider the cofiber sequence 
\begin{equation}\label{eqn: Sm ->S^V cofiber}
S^m\to S^V\to S^V/S^m.
\end{equation}
We obtain an associated map of exact sequences
\[
\begin{tikzcd}
\left[S^V/S^m,TOP/O\right]^{C_p}\arrow{r}\arrow{d}&\left[S^V,TOP/O\right]^{C_p}\arrow{r}\arrow{d}{f}&\left[S^m,TOP_{C_p}/O_{C_p}\right]\arrow{d}\\
\left[S^V/S^m,BO\right]^{C_p}\arrow{r}{g}&\left[S^V,BO\right]^{C_p}\arrow{r}&\left[S^m,BO_{C_p}\right]
\end{tikzcd}
\]
By Proposition \ref{prop: chern class vanish}, the right vertical map is rationally trivial.
Indeed, if we write our $C_p$-vector bundle over $S^m$ as $E\oplus E'$ where $C_p$ acts trivially on $E'$ and freely away from the zero-section on $E$, then the vector bundle is determined stably by the Chern classes associated to $E$ and the Pontryagin classes of $E'$.
Proposition \ref{prop: chern class vanish} implies that the Chern classes vanish, which implies that the Pontryagin classes of $E$ vanish.
Now $E\oplus E'$ must be trivial as a topological microbundle, so using the fact that $BO\to BTOP$ is a rational equivalence, the Pontryagin classes of $E\oplus E'$ must be trivial.
Therefore, the Pontryagin classes of $E'$ are also trivial.

To prove the proposition, it suffices to show that the image of $f$ intersects the image of $g$ trivially after rationalization.
The left-hand side may be identified with $[(S^V/S^m)/C_p,BO]$ since $C_p$ acts freely away from $S^m$.
A transfer argument shows that this is rationally isomorphic to $[S^{|V|}/S^m,BO]$.
Recall that $BO$ is rationally a product of Eilenberg--MacLane spaces.
The reduced rational cohomology of $S^{|V|}/S^m$ is $\Q$ in degrees $|V|$ and $m+1$.
It vanishes in other degrees.
Since $m$ is always the same parity as $|V|$, there are two cases to consider: the case where $|V|=4k$ and the case where $m=4k+1$.

When $|V|=4k$, the composition
\begin{equation}\label{eqn:BOseq}
[S^V/S^m,BO]^{C_p}\to [S^V,BO]^{C_p}\to[S^{|V|},BO]
\end{equation}
is rationally an isomorphism.
Indeed, the map $[S^{|V|}/S^m,BO]\to[S^{|V|},BO]$ is rationally an isomorphism, and under the identifications above, we obtain a map $[S^V/S^m,BO]^{C_p}\to[S^{|V|},BO]$ which is $p$ times the composition \eqref{eqn:BOseq}. Since
\[
[S^V,TOP/O]^{C_p}\to [S^V,BO]^{C_p}\to [S^V,BTOP]^{C_p}\to[S^{|V|},BTOP]
\]
is trivial and $BO\to BTOP$ is nonequivariantly a rational homotopy equivalence, it follows that $[S^V,TOP/O]^{C_p}\to[S^V,BO]^{C_p}\to[S^{|V|},BO]$ is rationally trivial.
But since (\ref{eqn:BOseq}) is rationally an isomorphism, the image of $f$ intersects the image of $g$ trivially after rationalization.

We now consider the case $m=4k+1$.
In this case, the map $[S^{m+1},BO]\to [S^{|V|}/S^m,BO]$ coming from the cofiber sequence (\ref{eqn: Sm ->S^V cofiber}) is rationally an isomorphism.
By considering the diagram
\[
\begin{tikzcd}
    \left[S^{m+1},BO\right]^{C_p}\arrow{r}\arrow{d}&\left[S^V/S^m,BO\right]^{C_p}\arrow{d}\\
    \left[S^{m+1},BO\right]\arrow{r}&\left[S^V/S^m,BO\right]
\end{tikzcd}
\]
and using that the right vertical arrow and the bottom horizontal arrow are rational isomorphisms, it is clear that the top horizontal arrow is a surjection.
Therefore, $g$ is trivial.
\end{proof}

\begin{proof}[Proof of Theorem \ref{thm: obstructing actions2}]
Suppose $\Sigma$ is a homotopy $n$-sphere with a smooth $C_p$-action whose fixed set is $m$-dimensional.
Suppose either $m\neq 2$ or that $p\equiv 3$ or $5$ mod $8$.
By Proposition \ref{prop: lee}, every element in the $p\Theta_n$-coset of $\Sigma$ has such an action so we may assume that the order of $\Sigma$ in $\Theta_n$ is a power of $p$. 
Let $x \in\pi_{|V|}F_{(p)}$ be an element mapping to $x_1 :=PT(\Sigma)\in\pi_{|V|}(F/O)_{(p)}$.
We show that $x$ is in the image of the restriction $\pi_V^{C_p}F_{(p)}\to\pi_{|V|}F_{(p)}$.

By Proposition \ref{prop: detection by stable smoothings of S^V}, $\Sigma$ is in the image of the restriction map $\pi_V^{C_p}(TOP/O)_{(p)}\to\pi_{|V|}(TOP/O)_{(p)}$ where $V$ is a representation with $|V^{C_p}|=m$. The commutative diagram
\[
\begin{tikzcd}
    \pi_V^{C_p}(TOP/O)_{(p)}\arrow{r}\arrow{d}{\res}&\pi_V^{C_p}(F/O)_{(p)}\arrow{d}{\res}\\
    \pi_{|V|}(TOP/O)_{(p)}\arrow{r}&\pi_{|V|}(F/O)_{(p)}
\end{tikzcd}
\]
then implies that $x_1$ can be pulled back to some $x_2\in\pi_V^{C_p}(F/O)_{(p)}$.

   %First, note that the following diagram commutes
    %\[
    %\begin{tikzcd}
    %\left[ S^V, (F/O)_{(p)} \right]^{C_p} \arrow{r}{f^*_{C_p}} \arrow{d}{\res} & \left[ \Sigma, (F/O)_{(p)} \right]^{C_p} \arrow{d}{\res} \\
    %\left[ S^{|V|}, (F/O)_{(p)} \right] \arrow{r}{f^*} & \left[ \Sigma, (F/O)_{(p)} \right]
    %\end{tikzcd}
    %\]
    %so $\bar{\alpha}$ is in the image of $\op{res}:\pi_V^{C_p}(F/O)_{(p)}\to\pi_{|V|}(F/O)_{(p)}$.
    Now consider the diagram
    \[
    \begin{tikzcd}
    \pi_V^{C_p}O_{(p)}\arrow{r}\arrow{d}&\pi_V^{C_p} F_{(p)} \arrow{r} \arrow{d}{\res} & \pi_V^{C_p}(F/O)_{(p)} \arrow{r} \arrow{d}{\res} & \pi_V^{C_p} BO_{(p)} \\
    \pi_{|V|}O_{(p)}\arrow{r}&\pi_{|V|}F_{(p)} \arrow{r} & \pi_{|V|} (F/O)_{(p)}
    \end{tikzcd}.
    \]
    The element $x_2$ is in the image of $\pi_V^{C_p}(TOP/O)_{(p)}$ and the composite $\pi_V^{C_p}(TOP/O)_{(p)}\to \pi_V^{C_p}(F/O)_{(p)}\to\pi_V^{C_p}BO_{(p)}$ is precisely the map considered in Proposition \ref{prop: TOP/O->F/O rationally triv}.
    Therefore, Proposition \ref{prop: TOP/O->F/O rationally triv} and exactness of the top row imply that $x_2$ pulls back to an element $x_3\in\pi_V^{C_p}F_{(p)}$.
    Now, $\res (x_3)$ might not be $x$ due to the choices made, but since the left vertical map is surjective by Lemma \ref{lem: res KO}, we may choose another $x_3$ to ensure $\res(x_3)=x$ as desired.
\end{proof}

\begin{remark}
    Lemma \ref{lemma: K-theory of rep sphere} is not true for $p=2$ so we need $p$ to be odd in Theorem \ref{thm: obstructing actions2}.
    However, it may be possible to refine our arguments to study $C_2$-actions.
\end{remark}

\section{Realizing actions}\label{sec: realizing}
In this section, we prove Theorem \ref{thm: detection by stable homotopy2}.
The main difficulty is the lack of an equivariant product structure theorem. Nonequivariantly, the product structure theorem implies that
\[
\pi_i TOP(n)/O(n)\cong\pi_i TOP/O
\]
for $i\le n$ and $n\ge 5$.
This isomorphism also holds for $n<5$ and $i\le n$.
We refer to \cite[Essay V, Section 5]{KirbySiebenmann} for details in the case $n\neq 4$.
When $n=4$, this follows from \cite[Chapter 8]{FreedmanQuinn}.
While equivariant stable homotopy theory allows us to describe stable $G$-smoothings, these need not give $G$-smoothings.
The work of Madsen--Rothenberg determines when the equivariant homotopy groups of $TOP(V)$ stabilize.

\begin{definition}
    A $C_p$-representation is \emph{topologically stable} if $4<2|V^{C_p}|<|V|-1$.
\end{definition}

\begin{remark}
    Our definition of topologically stable differs slightly from that used in \cite{MadsenRothenberg2,MadsenRothenbergAut}.
    For most of their paper, they also require $|V^{C_p}|>6$.
    Our result uses the proof of \cite[Theorem 3.12]{MadsenRothenberg2} which only requires $|V^{C_p}|>2$.

    Madsen--Rothenberg's definition of topologically stable also asserts that $2|V^{C_p}|<|V|$.
    The proof of \cite[Theorem 3.12]{MadsenRothenberg2} shows that the fiber of a certain map is highly connected.
    We will need the fiber to be slightly more connected than in their situation, which is achieved by making our slightly stronger dimension assumption.
\end{remark}

We will show that $\mc{S}_{C_p}(S^V)\to\mc{S}^{st}_{C_p}(S^V)$ is surjective at odd primes when $V$ is a topologically stable representation.
Recall that, since we assume $|V^{C_p}|>2$, $\mc{S}_{C_p}(S^V)$ has the structure of an abelian group.
The main technical result of this section is as follows.

\begin{theorem}\label{thm: C_p stability}
Let $V$ be a topologically stable $C_p$-representation.
Then, after inverting 2,
\[
\mc{S}_{C_p}(S^V)\to\mc{S}^{st}_{C_p}(S^V)
\]
is surjective.
\end{theorem}

The proof of Theorem \ref{thm: C_p stability} can be broken into two pieces.
We begin with a stable $C_p$-smoothing of the representation sphere $S^V$.
First, we show that the linear reduction of the equivariant topological microbundle restricted to the fixed set comes from something lower-dimensional.
Then, we show that the smooth structure on the complement of the fixed set also comes from something lower-dimensional.
By gluing together an equivariant smoothing of a neighborhood of the fixed set to an equivariant smoothing of its complement, we obtain an ``unstable'' representative of the original stable smoothing.

Throughout this section, we will write $V=V'\oplus\R^m$ and $W=W'\oplus\R^n$ where $V'$ and $W'$ are representations which are free away from the origin.

\subsection{The Fixed Set}

Recall that $TOP_{C_p}(V)\subseteq TOP(V)$ denotes the homeomorphisms that commute with the $C_p$-action.

\begin{prop}\label{prop: C_p stability}
    Let $V$ be a topologically stable $C_p$-representation and let $m=|V^{C_p}|$.
    Let $W$ be any $C_p$-representation containing $\R^3$ as a summand.
    Then, after inverting $2$,
    \[
    \pi_m TOP_{C_p}(V)/O_{C_p}(V)\to\pi_m TOP_{C_p}(V\oplus W)/O_{C_p}(V\oplus W)
    \]
    surjects onto the kernel of
    \[
    \pi_mTOP_{C_p}(V\oplus W)/O_{C_p}(V\oplus W)\to\pi_mBO_{C_p}(V\oplus W).
    \]
\end{prop}
\begin{proof}
    First, we show that it suffices to prove an analogous statement for equivariant $PL$-homeomorphisms. 
    Let $U$ be a $C_p$-representation.
    Madsen and Rothenberg \cite{MadsenRothenbergAut} show that the maps
\[
F_{C_p}(U)/TOP_{C_p}(U)\to F_{C_p}/TOP_{C_p}, \quad 
F_{C_p}(U)/PL_{C_p}(U)\to F_{C_p}/PL_{C_p}
\]
induce isomorphisms on $\pi_k$ for $k < |U^{C_p}|-2$. 
They also show that the homotopy groups of $TOP_{C_p}/PL_{C_p}$ are $2$-torsion. It follows that if $m, V$, and $W$ are as in the statement of the proposition, then
\[
\pi_m TOP_{C_p}(V\oplus W)/PL_{C_p}(V\oplus W)
\]
is $2$-torsion.

Now, consider the diagram
\[
\begin{tikzcd}
\pi_m PL_{C_p}(V)/O_{C_p}(V) \arrow{r}{f} \arrow{d} & \pi_m PL_{C_p}(V \oplus W)/O_{C_p}(V \oplus W) \arrow{r}{f'} \arrow{d} & \pi_m BO_{C_p}(V \oplus W) \arrow{d}{=} \\
\pi_m TOP_{C_p}(V)/O_{C_p}(V) \arrow{r}{g} & \pi_m TOP_{C_p}(V \oplus W)/O_{C_p}(V \oplus W) \arrow{r}{g'} & \pi_m BO_{C_p}(V \oplus W).
\end{tikzcd}
\]
The rows are not exact but the squares commute.
When $W$ contains a trivial subrepresentation of rank at least $3$, the middle map is surjective after inverting $2$.
Therefore, if $f$ surjects onto the kernel of $f'$ then $g$ surjects onto the kernel of $g'$ (after inverting $2$).

We now show that $f$ surjects onto the kernel of $f'$ in the diagram above.
    By \cite[Proposition 2.7]{MadsenRothenberg2} and the discussion preceding \cite[Lemma 2.1]{MadsenRothenberg2}, there are isomorphisms
    \[
    \pi_mPL_{C_p}(V)\cong\pi_m\widetilde{PL}_{C_p}(S(V'))\times\pi_mPL(m)
    \]
    and
    \[
    \pi_mPL_{C_p}(V\oplus W)\cong\pi_m\widetilde{PL}_{C_p}(S(V'\oplus W'))\times\pi_m PL(m+n).
    \]
    Here, $\widetilde{PL}_{C_p}(S(V'))$ denotes the equivariant $PL$-block homeomorphisms of the unit sphere of $V'$.
    This is the same as the $PL$-block homeomorphisms of a lens space, which can be studied with surgery.
    The proof of \cite[Theorem 3.12]{MadsenRothenberg2} shows that
    \[
    \pi_{m}\widetilde{PL}_{C_p}(S(V'\oplus W'))/\widetilde{PL}_{C_p}(S(V'))=0
    \]
    as we have assumed that $2m+2<|V|$ (here is where it does not suffice to use the bound $2m<|V|$ that Madsen and Rothenberg consider).
    Therefore the map
    \[
    \pi_m\widetilde{PL}_{C_p}(S(V'))\to\pi_m\widetilde{PL}_{C_p}(S(V'\oplus W'))
    \]
    is a surjection.
    
    The product structure theorem implies that $\pi_i PL(m)/O(m)\to\pi_i PL(m+n)/O(m+n)$ is an isomorphism for $i\le m$.
    Hence
    \[
    \pi_mO(m+n)/O(m)\to \pi_mPL(m+n)/PL(m)
    \]
    is an isomorphism.
    The result follows from considering the following diagram:
    \[
    \begin{tikzpicture}[scale=2.0]
        \node (A) at (0,1) {$\pi_m O_{C_p}(V)$};\node (B) at (2,1) {$\pi_mPL_{C_p}(V)$};\node (C) at (4,1) {$\pi_m PL_{C_p}(V)/O_{C_p}(V)$}; \node (D) at (6,1) {$\pi_m BO_{C_p}(V)$};
        \node (E) at (0,0) {$\pi_m O_{C_p}(V\oplus W)$};\node (F) at (2,0) {$\pi_m PL_{C_p}(V\oplus W)$};\node (G) at (4,0) {$\pi_m \dfrac{PL_{C_p}(V\oplus W)}{O_{C_p}(V\oplus W)}$};\node (H) at (6,0) {$\pi_m BO_{C_p}(V\oplus W)$};
        \node (I) at (0,-1) {$\pi_m \frac{O(m+n)}{O(m)}$};\node (J) at (2,-1) {$\pi_m \frac{PL(m+n)}{PL(m)}$};
        \path[->] (A) edge (B) (B) edge (C) (C) edge (D) (A) edge (E) (B) edge (F) (C) edge (G) (D) edge (H) (E) edge (F) (F) edge (G) (G) edge (H) (E) edge (I) (F) edge (J) (I) edge node[above]{$\cong$} (J);
    \end{tikzpicture}
    \]
    The rows and the second column are exact.
    The lower term in the first column is the summand of the exact sequence that is relevant to our proof. 
    The result follows if an element of $\pi_m\frac{PL_{C_p}(V\oplus W)}{O_{C_p}(V\oplus W)}$ can be pulled back to an element of $\pi_m PL_{C_p}(V\oplus W)$ which is in the image of $\pi_m PL_{C_p}(V)$.
    Using that $\pi_m BO(m)\to\pi_mBO(m+n)$ is injective, one may check that any lift can be modified so that this is the case.
\end{proof}

\begin{remark}
    The proof of Proposition \ref{prop: C_p stability}  depends crucially on $p$ being odd.
    Madsen and Rothenberg also analyze the behavior of $PL_{C_2}(V\oplus W)/PL_{C_2}(V)$ in \cite[Section 4]{MadsenRothenberg2}.
    They find that, as $W$ gets larger, the amount of $2$-torsion in $\pi_m PL_{C_2}(V\oplus W)/PL_{C_2}(V)$ increases.
    Essentially, this is due to the fact that the surgery groups $L_m(C_2)$ differ from $L_m(C_p)$ (even when we only consider the standard involution on the group ring $\Z[C_2]$).
\end{remark}

\begin{remark}
    Kirby and Siebenmann show that $TOP/PL\simeq K(\Z/2,3)$ so one may also study exotic spheres by considering the homotopy groups of $PL/O$ rather than those of $TOP/O$.
    The equivariant $PL$-groups are much easier to work with.
    For instance, the homotopy groups of $F_{C_p}/TOP_{C_p}$ contain $2$-torsion arising from the $C_2$-Tate cohomology of lower $K$-theory groups.
    The homotopy groups of $F_{C_p}/PL_{C_p}$ also has $2$-torsion, but this comes from the $2$-torsion of $L(e)$ and $L^s(C_p)$ (where the $2$-torsion of the latter comes from the $L(e)$ summand).
    In particular, we expect the $2$-torsion coming from $F_{C_p}/PL_{C_p}$ to admit a geometric description in terms of Kervaire invariants.
    However, an equivariant analogue of smoothing theory has not been written down for the $PL$-case, so we have opted to work in the more cumbersome $TOP$ setting.
\end{remark}

\begin{prop}\label{prop: C_p stability over nbhd of fp set}
    Suppose $f:M\to S^V\times W$ represents a stable $C_p$-smoothing in $\mc{S}^{st}_{C_p}(S^V)$ and that $V$ is topologically stable.
    Then there is a $C_p$-smoothing $\phii:E\to Nbhd(S^m)$ of a neighborhood of the fixed set $S^m$ of $S^V$ such that $[\phii]=[f|_{Nbhd(M^{C_p})}]$ in $\mc{S}^{st}_{C_p}(Nbhd(S^m))_{(p)}$.
\end{prop}
\begin{proof}
    First, we show that, if $W$ is taken to be sufficiently large, then the restriction $TM|_{M^{C_p}}$ is a product $C_p$-vector bundle (i.e., it is a $C_p$-vector bundle of the form $M^{C_p}\times U$ for some representation $U$).
    This will allow us to apply Proposition \ref{prop: C_p stability}.
    
    Restricting to the fixed set gives a homeomorphism $M^{C_p}\to S^{m}\times\R^n$.
    Since $M^{C_p}$ is a smooth manifold, the product structure theorem implies it is diffeomorphic to $\Sigma\times\R^n$ for some homotopy $m$-sphere $\Sigma$ (in the case $m+n=4$, we may take $W$ to be larger so this statement holds).
    Moreover, the composition
    \[
    M^{C_p}\xrightarrow{TM|_{M^{C_p}}}BO_{C_p}\to BTOP_{C_p}
    \]
    is trivial since the tangent bundle of $S^V\times W$ is a product when restricted to $S^m\times\R^n$.
    It follows from Proposition \ref{prop: chern class vanish} that the Chern classes of the normal bundle of $M^{C_p}$ are trivial.
    Therefore, after taking $W$ larger if necessary, the normal bundle of $M^{C_p}$ is isomorphic to the product bundle $M^{C_p}\times(V'\oplus W')$.
    We may also assume that $W$ includes a copy of the trivial representation.
    Then the restriction of the tangent bundle to $M^{C_p}$ is trivial as a $C_p$-vector bundle since homotopy spheres are stably parallelizable.
    So, the restriction of $f$ to a neighborhood of $M^{C_p}$ determines a $C_p$-smoothing of a neighborhood of $S^m\times\R^n$ whose classifying map $Tf^{C_p}:S^m\to TOP_{C_p}(V\oplus W)/O_{C_p}(V\oplus W)$ is an element of $\ker\left(\pi_m TOP_{C_p}(V\oplus W)/O_{C_p}(V\oplus W)\to\pi_m BO_{C_p}(V\oplus W)\right)$.
    
    By Proposition \ref{prop: C_p stability}, there is a $C_p$-vector bundle $E$ over $S^m$ with fiber $V$ and an equivariant, fiber-preserving embedding $i:E\to TS^m\times V'$ such that $i\times\op{id}_W:E\times W\to TS^m\times (V'\oplus W)$ may be identified with $Tf^{C_p}$ as an element of $[S^m,TOP_{C_p}(V\oplus W)/O_{C_p}(V\oplus W)]$.
    In particular, $E$ is a smooth $C_p$-manifold and there is a $C_p$-diffeomorphism $\phii^{C_p}:E\times W\to Nbhd(M^{C_p})$ such that $f|_{Nbhd(M^{C_p})}$ is equivariantly isotopic to $(i\times\op{id}_W)\circ(\phii^{C_p})^{-1}$.
    On fixed sets, $(i\times id_W)^{C_p}:E^{C_p}\times \R^n\to TS^m\times \R^n$ may be identified with the reduction given by a homotopy sphere $T\Sigma \times \R^n\to TS^m\times \R^n$ and, as a smooth $C_p$-manifold, $E$ is diffeomorphic to the total space of a $V$-bundle over $\Sigma$.   
\end{proof}

\subsection{Smoothing the Exterior}
If $f:M\to S^V\times W$ is a $C_p$-smoothing as above, then removing an equivariant tubular neighborhood of the fixed set gives a $C_p$-smoothing of $(S^V\times W)\setminus f(Nbhd(M^{C_p}))$.
Our goal is now to study the $C_p$-smoothings of this space which agree with $f$ in a neighborhood of the boundary.
Since $C_p$ acts freely here, this is equivalent to a smoothing on the quotient.
The smoothings of the quotient which agree with a fixed smoothing on the boundary are classified by
\[
[(S^V\times W)_{C_p}/(S^V\times W)^{C_p},TOP/O]=[(S^V)_{C_p}/(S^V)^{C_p},TOP/O].
\]
The right-hand side classifies the smoothings of $(S^V)_{C_p}\setminus \phii(Nbhd(E^{C_p}))$ relative to a smoothing of the boundary where $\phii$ and $E$ are as in Proposition \ref{prop: C_p stability over nbhd of fp set}.
This homotopy-theoretic description suggests that the equivariant smoothing away from the fixed set given by $f$ should come from an equivariant smoothing of a lower-dimensional space.
We show that this is indeed the case.

We make the following abbreviation.
If $M$ is a locally linear $C_p$-manifold, define $X(M):=(M\setminus Nbhd(M^{C_p}))/C_p$, so $X(S^V)$ and $X(S^V\times W)$ are the manifolds discussed above.
We may regard $X(S^V)$ as the submanifold of $X(S^V\times W)$ corresponding to elements whose $W$-coordinate is $0$.
For a manifold $Y$, let $\tau Y$ denote the tangent microbundle.

The following is immediate.
\begin{lemma}\label{lem: tangent microbundle of exterior}
    The restriction of $\tau X(M\times W)$ to $X(M)$ is isomorphic to $\tau X(M)\oplus \nu$ for some topological microbundle $\nu$.
\end{lemma}

Let $\eta$ be a $C_p$-smoothing of $Nbhd(M^{C_p})$.
After removing the fixed set of $Nbhd(M^{C_p})$, taking the quotient by the group action, and applying the product structure theorem, we obtain a smoothing $\bar{\eta}$ of $\partial X(M)$.
Consider the maps
\[
\mc{S}(X(M),\bar{\eta})\xleftarrow{\cong}\mc{S}_{C_p}(M,\eta)\xrightarrow{F}\mc{S}_{C_p}(M\times W,\eta\times\op{Id}_W)\xrightarrow{\cong}\mc{S}(X(M\times W),\overline{\eta\times\op{Id}_{W}})
\]
of pointed sets.
The outer maps are bijections; an inverse may be constructed by taking the $C_p$-cover of a smoothing and attaching the smooth $C_p$-manifold determined by $\eta$.
The map $F$ sends a $C_p$-smoothing to its product with $W$.

\begin{prop}\label{prop: smoothing the exterior}
    The map $F$ defined above is a bijection.
\end{prop}
\begin{proof}
    We show that the composite $\bar{F}:\mc{S}(X(M),\bar{\eta})\to\mc{S}(X(M\times W),\overline{\eta\times\op{Id}_W})$ is a bijection.
    The left-hand side is in bijection with homotopy classes of lifts of
    \[
    \begin{tikzcd}
    \partial X(M) \arrow{rr}{\bar{\eta}} \arrow{d} & & BO \arrow{d} \\
    X(M) \arrow[dashed,urr,"\psi"] \arrow[rr,swap,"\tau X(M)"] & & BTOP.
    \end{tikzcd}
    \]
    The right-hand side is in bijection with homotopy classes of lifts of
    \[
    \begin{tikzcd}
    \partial X(M \times W) \arrow{rr}{\overline{\eta \times \operatorname{Id}_W}} \arrow{d} & & BO \arrow{d} \\
    X(M\times W) \arrow[dashed,urr,"\Psi"] \arrow[rr,swap,"\tau X(M \times W)"] & & BTOP.
    \end{tikzcd}
    \]
    A choice of smoothing of $X(M\times W)$ restricting to $\overline{\eta\times\op{Id}_W}$ on the boundary determines a bijection from this set of lifts to $[X(M\times W)/\partial X(M\times W),TOP/O]$.
    Restriction to $X(M)/\partial X(M)$ gives a bijection to $[X(M)/\partial X(M),TOP/O]$.
    Under this bijection, a lift $\Psi$ gets sent to a lift
    \[
    \begin{tikzcd}
    \partial X(M) \arrow{rr}{\bar{\eta} \oplus E} \arrow{d} & & BO \arrow{d} \\
    X(M) \arrow[dashed,urr,"\Psi|_{X(M)}"] \arrow[rr,swap,"\tau X(M) \oplus E"] & & BTOP
    \end{tikzcd}
    \]
    where $E$ is the bundle in Lemma \ref{lem: tangent microbundle of exterior}.
    
    We may therefore identify the target of $\bar{F}$ with the lifts of $\tau(X)\oplus E$.
    With this identification, $F$ sends a lift $\psi$ of $\tau X(M)$ to the lift $\psi\oplus E$ of $\tau X(M)\oplus E$.
    Since we are working stably, this is a bijection.
    Indeed, the inverse is given by sending a lift $\psi$ of $\tau X(M)\oplus E$ to the lift $\psi\oplus -E$ of $\tau(X)$.
\end{proof}

\begin{proof}[Proof of Theorem \ref{thm: C_p stability}]
    Suppose $f:M\to S^V\times W$ represents a stable $C_p$-smoothing satisfying the hypotheses of Theorem \ref{thm: C_p stability}.
    We construct a $C_p$-smoothing of $S^V$ stably equivalent to $M$ using Propositions \ref{prop: C_p stability over nbhd of fp set} and \ref{prop: smoothing the exterior}.
    
    Let $\phii:E\to Nbhd(S^m)\subseteq S^V$ be as in Proposition \ref{prop: C_p stability over nbhd of fp set}.
    Then $f$ determines an element of $\mc{S}_{C_p}(S^V\times W,\phii\times\op{Id}_W)$ and $F^{-1}(f)$ defines a $C_p$-smoothing of $S^V$ stably isotopic to $f$.
\end{proof}

\begin{proof}[Proof of Theorem \ref{thm: detection by stable homotopy2}]
We consider the following diagram:
\[
\begin{tikzcd}
& \mathcal{S}_{C_p}(S^V) \arrow{d} & \pi_V^{C_p} S^0 \arrow{d} & \\
\pi_{V \oplus \mathbb{R}}^{C_p} F/TOP \arrow{d} \arrow{r} & \pi_V^{C_p}TOP/O \arrow{r} \arrow{d} & \pi_V^{C_p}F/O \arrow{d}\arrow{r} & \pi_V^{C_p}F/TOP \arrow{d} \\
\pi_{|V|+1} F/TOP \arrow{r} & \pi_{|V|}TOP/O \arrow{r} & \pi_{|V|} F/O \arrow{r} & \pi_{|V|}F/TOP
\end{tikzcd}
\]
Here, the rows are exact and the map $\pi_V^{C_p}S^0 \to\pi_V^{C_p} F/O$ comes from the identification $\pi_V^{C_p} F=\pi_V^{C_p}S^0$.
Away from $2$, Madsen and Rothenberg \cite{MadsenRothenbergAut} showed that there is an isomorphism
\[
\sigma_{C_p}:\pi^{C_p}_VF/TOP\otimes\Z\left[\frac{1}{2}\right]\to\left(\widetilde{KO}^0_{C_p}(S^V)\oplus \widetilde{KO}^0(S^{V^{C_p}})\right)\otimes\Z\left[\frac{1}{2}\right].
\]
This is analogous to the nonequivariant setting where Sullivan showed there is an equivalence $\sigma:F/TOP\to BO$ after inverting $2$.
We claim that the left vertical map is surjective after inverting $2$.
By comparing the construction of $\sigma_{C_p}$ \cite[Section 6]{MadsenRothenberg2} and the construction of $\sigma$ \cite[Chapter 4D]{MadsenMilgram} it suffices to show that the restriction $\widetilde{KO}^0_{C_p}(S^V)\to\widetilde{KO}^0(S^{|V|})$ is surjective after inverting $2$.
But this is Lemma \ref{lem: res KO}.

The image of $\pi_{|V|+1}F/TOP\to \pi_{|V|}TOP/O$ consists of the bp-spheres.
By invoking Theorem \ref{thm: C_p stability}, we see that bp-spheres can be given smooth actions so that they are equivariantly homeomorphic to $V$ provided $V$ is topologically stable.

It remains to analyze the Pontryagin--Thom invariant.
We may assume that the Pontryagin--Thom invariant of $\Sigma$ in $\op{coker}J_{|V|}$ has order a power of $p$.
By Lemma \ref{lemma: K-theory of rep sphere}, $\pi_V^{C_p}F/TOP$ has no odd torsion.
The result follows from this observation, Theorem \ref{thm: C_p stability}, and a diagram chase.
\end{proof}

\section{From equivariant to nonequivariant stable homotopy theory}\label{Sec:Reform}

Throughout this and subsequent sections, everything is implicitly $p$-complete. 

In the previous sections, we related the study of $C_p$-actions on homotopy spheres to the restriction map $\res_V : \pi_V^{C_p}(S^0) \to \pi_n(S^0)$. In this section, we study this restriction map in detail and relate it to maps involving lens spectra as in Theorem \ref{equi nonequi thm}.

\subsection{Spoke and representation spheres}

Let $\lambda$ be the irreducible 2-dimensional $C_p$-representation defined in Remark \ref{rmk:SW}.

\begin{definition}[The spoke sphere]\label{def:spoke}
The \emph{spoke sphere} $S^\Yright$ is the $C_p$-space defined as the homotopy cofiber of the collapse map ${C_p}_+ \to S^0$, which is the unreduced suspension of $C_p$.  We then let $S^{k\lambda + \Yright} = S^{k\lambda} \wedge S^{\Yright}$ for any $k \in \mathbb Z$. 
\end{definition}

\begin{lemma}  The equivariant S-dual of the cofibration sequence
$$ C_{p+} \rightarrow S^0 \rightarrow S^{\Yright}$$
is a cofibration sequence 
$$ S^{-\lambda + \Yright} \rightarrow S^0 \xrightarrow{tr} C_{p+}.$$
\end{lemma}

\begin{proof}  We show that there is an equivariant cofibration sequence
$$ S^{\Yright} \rightarrow S^{\lambda} \xrightarrow{tr} C_{p+}\wedge S^{\lambda}.$$
Recall that one can define the transfer $S^{\lambda} \xrightarrow{tr} C_{p+}\wedge S^{\lambda}$ as follows.  One embeds $C_p$ equivariantly into $\lambda$, removes open disks about these $p$ points, and lastly performs the Pontryagin--Thom collapse. The closed subset of $S^{\lambda}$ that is collapsed to the basepoint of $C_p \wedge S^{\lambda}$ is $S^{\lambda}$ minus these $p$ open disks.  Now one observes that this closed set equivariantly deformation retracts onto a copy of $S^{\Yright}$.
\end{proof}

\subsection{Lens spectra}

\begin{definition}[Lens spectra] For all $k \in \mathbb{Z}$ and $e \in \{0,1\}$ the \emph{$(2k+e)$-th stunted lens spectrum} is defined by
$$L^\infty_{2k+e} := \begin{cases}
 {EC_p}_+ \wedge_{C_p} S^{k \lambda} & \text{if } e = 0, \\  {EC_p}_+ \wedge_{C_p} S^{k \lambda + \Yright} & \text{if } e=1.
\end{cases} $$
\end{definition}

We note that $L^\infty_{2k}$ is equivalent to 
the Thom spectrum of the $k$-fold Whitney sum of the pullback of the tautological complex line bundle over $BS^1$ along $BC_p \to BS^1$.

\begin{definition}[Inclusion and transfer maps]
Applying ${EC_p}_+ \wedge_{C_p}(- \wedge S^{k\lambda})$ to the equivariant cofibration sequence
$$ {C_p}_+ \to S^0 \to S^\Yright  $$
yields a cofiber sequence of spectra
$$
S^{2k} \xrightarrow{i_{2k}} L^\infty_{2k} \to L^\infty_{2k+1}
$$
defining $i_{2k}$.

Similarly, applying ${EC_p}_+ \wedge_{C_p}(- \wedge S^{k\lambda})$ to the equivariant cofibration sequence
$$ S^{-\lambda + \Yright} \rightarrow S^0 \xrightarrow{tr} C_{p+}$$
yields a cofiber sequence of spectra
$$
S^{2k-1} \xrightarrow{i_{2k-1}} L^\infty_{2k-1} \to L^\infty_{2k} \xrightarrow{t_{2k}}  S^{2k}
$$
defining $i_{2k-1}$ and $t_{2k}$.
\end{definition}

\subsection{Isotropy separation and the $-1$-cell map}

Let $\widetilde{EC_p}$ denote the cofiber of $EC_{p+} \rightarrow S^0$.  Given a $C_p$-spectrum $X$, one thus has a natural cofibration sequence
$$ (EC_{p+} \wedge X)^{C_p} \rightarrow X^{C_p} \rightarrow (\widetilde{EC_p} \wedge X)^{C_p}.$$

The Adams isomorphism \cite{Ada84} says that there is a natural equivalence $X_{hC_p} \simeq (EC_{p+} \wedge X)^{C_p}$.  Meanwhile $(\widetilde{EC_p} \wedge X)^{C_p}$, denoted $\Phi^{C_p}(X)$, is the geometric fixed point functor satisfying the two key properties (see \cite[\S 2.5.2]{HHR16}):
\begin{itemize}
    \item  $\Phi^{C_p}(\Sigma_{C_p}^{\infty}Z) \simeq \Sigma^{\infty} (Z^{C_p})$ for any $C_p$-space $Z$;
    \item $\Phi^{C_p}(X) \wedge \Phi^{C_p}(Y) \simeq \Phi^{C_p}(X \wedge Y)$.
\end{itemize}

The cofibration sequence of spectra
$$ X_{hC_p} \rightarrow X^{C_p} \rightarrow \Phi^{C_p}(X)$$
is known as the isotropy separation sequence.

Applying this to the equivariant map $S^{-k\lambda} \xrightarrow{tr} C_{p+} \wedge S^{-k\lambda}$ yields a commutative diagram
\begin{equation*}
\SelectTips{cm}{}
\xymatrix{
L_{-2k}^\infty  \ar[r] \ar[d]^{t_{-2k}} & (S^{-k\lambda})^{C_p} \ar[r] \ar[d]^{tr} & S^0 \ar[d]\\
S^{-2k}  \ar[r]^-{\sim} & (C_{p+} \wedge S^{-k\lambda})^{C_p} \ar[r] & {*}}
\end{equation*}
with horizontal cofibration sequences.

\begin{definition}[The reduced lens spectrum and related maps]\label{constr:-1cell}
We write $\bar L_{-2k}^\infty$ for $(S^{-k\lambda})^{C_p}$ and let $\bar t_{2k}$ be the composite $\bar L_{-2k}^\infty \xrightarrow{tr} (C_{p+} \wedge S^{-k\lambda})^{C_p} \xleftarrow{\sim} S^{-2k}$.
Rotating the top cofiber sequence in the last diagram to the left one place defines a map $u_{-2k}: S^{-1} \rightarrow L_{-2k}^\infty$, so that there is a diagram
$
\SelectTips{cm}{}
\xymatrix{
S^{-1} \ar[r]^{u_{-2k}} & L_{-2k}^\infty \ar[r] \ar[d]^{t_{-2k}} & \bar L_{-2k}^\infty \ar[d]^{\bar t_{-2k}}\\
&   S^{-2k} \ar@{=}[r] & S^{-2k} }
$
with the top horizontal sequence a cofibration sequence.

\end{definition}

The following lemma will be needed in some of the applications.

\begin{lemma} For $k > 0$, the map $u_{-2k}: S^{-1} \to L^\infty_{-2k}$ is nonzero on mod $p$ homology. 
\end{lemma}

\begin{proof}
The isotropy separation sequence is natural with respect to the maps induced by $(-k-1)\lambda \to -k\lambda$. Taking the limit along $k$ yields a cofiber sequence
$$ S^{-1} \xrightarrow{\lim_k u_{-2k}} \lim_k  L^\infty_{-2k} \rightarrow \lim_k (S^{-k\lambda})^{C_p}.$$
Recalling that we are implicitly $p$-completing, we have
$$\lim_k (S^{-k\lambda})^{C_p}\simeq F(\colim_k S^{k\lambda},S)^{C_p} \simeq F(\widetilde{E}C_p, S)^{C_p} \simeq *,$$
where the last equivalence follows from the Segal conjecture for $C_p$ \cite{AGM85}. Thus $\lim_k u_{-2k}: S^{-1} \rightarrow \lim_k  L^\infty_{-2k}$ is an equivalence after $p$-completion and will agree, up to a $p$-adic unit, with the ``standard map" constructed as the colimit of the $S$-duals of maps $\Sigma L_{-N}^{2k-1} \rightarrow \Sigma L_0^{2k-1} \rightarrow S^1$.  But the standard map has the desired property. 
\end{proof}

\begin{remark} It is surely possible to prove the last lemma without resorting to use of the Segal Conjecture, but the proof above is as least reasonably short.
\end{remark}

\subsection{Proof of Theorem \ref{equi nonequi thm}}

Let $V$ be an $n$-dimensional $C_p$-representation with fixed points of codimension $2k$ so that, $p$-locally, $S^V$ will be  equivariantly equivalent to $\Sigma^{n-2k}S^{k\lambda}$.  Then
$$ \pi_V^{C_p}(S^0) \simeq [\Sigma^{n-2k}S^{k\lambda}, S^0]^{C_p} = [S^{n-2k},S^{-k\lambda}]^{C_p} = \pi_{n-2k}((S^{-k\lambda})^{C_p}),$$
and the restriction map $\pi_V^{C_p}(S^0) \rightarrow \pi_n(S^0)$
identifies with the map on $\pi_{n-2k}$ induced by 
$$ p^*: (S^{-k\lambda})^{C_p} \rightarrow Map(C_{p+}, S^{-k\lambda})^{C_p},$$
with $p: C_{p+} \rightarrow S^0$ the projection.

Since for any $C_p$-spectrum $X$, there is a commutative diagram
\begin{equation*}
\SelectTips{cm}{}
\xymatrix{
& X  \ar[dl]_-{tr \wedge 1_X} \ar[dr]^{Map(p,1_X)}& \\
C_{p+}\wedge X   \ar[rr]^-{\sim}& & F(C_{p+}, X), }
\end{equation*}
the map $p^*$ will be equivalent to 
$$ \bar t_{-2k}: \bar L_{-2k}^\infty = (S^{-k\lambda})^{C_p} \xrightarrow{tr}(C_{p+} \wedge S^{-k\lambda})^{C_p} \xleftarrow{\sim} S^{-2k}.$$
We have shown that there is a commutative square
\begin{equation*}
\SelectTips{cm}{}
\xymatrix{
\pi_V^{C_p}(S^0)  \ar[rr]^{\res_V} \ar[d]^{\wr} && \pi_n(S^0) \ar@{=}[d]\\
[S^{n-2k}, \bar L_{-2k}^\infty]  \ar[rr]^-{\bar{t}_{-2k*}}  && [S^{n-2k}, S^{-2k}],  \\ }
\end{equation*}
which is the top square in the statement of Theorem \ref{equi nonequi thm}.

The next proposition shows that the bottom square in the statement of Theorem \ref{equi nonequi thm},
\begin{equation*}
\SelectTips{cm}{}
\xymatrix{
[S^{n-2k}, \bar L_{-2k}^\infty]  \ar[rr]^-{\bar{t}_{-2k*}} \ar[d]^{\wr} && [S^{n-2k}, S^{-2k}] \ar@{=}[d] \\ 
[L_{2k}^\infty, S^{2k-n}] \ar[rr]^-{i_{2k}^*} && [S^{2k}, S^{2k-n}], \\ }
\end{equation*}
also commutes, finishing the proof of the theorem.

\begin{prop} For $k>0$, there is an equivalence $DL_{2k}^\infty \simeq \bar L_{-2k}^\infty$ so that the diagram
\begin{equation*}
\SelectTips{cm}{}
\xymatrix{
DL_{2k}^\infty  \ar[rr]^{\sim} \ar[dr]_-{Di_{2k}} && \bar L_{-2k}^\infty \ar[dl]^-{\bar t_{-2k}}\\
&S^{-2k} & }
\end{equation*}
commutes, where $D$ denotes $S$-duality.
\end{prop}

\begin{proof}  We have equivalences
$$\bar L_{-2k}^\infty = (S^{-k\lambda})^{C_p} = Map(S^{k\lambda},S^0)^{C_p} \xrightarrow{\sim} Map(S^{k\lambda},S^0)^{hC_p}= Map((S^{k\lambda})_{hC_p},S^0) = DL_{2k}^\infty,$$
where the middle equivalence is the equivalence of the Segal conjecture.  From our definitions, it is easy to trace through this equivalence to see that the dual of $i_{2k}$ is $\bar t_{-2k}$.   
\end{proof}

\subsection{Filtering the extension and lifting criteria}

In applications of Theorems \ref{thm: obstructing actions} and \ref{thm: detection by stable homotopy}, we need to compute things about the extension and lifting problems, given $x \in \pi_n(S^0)$:
\begin{itemize}
\item Does there exists an extension $\SelectTips{cm}{}
\xymatrix{
 S^{2k} \ar[r]^{i_{2k}} \ar[d]^-{x} & L_{2k}^\infty \ar@{.>}[dl] \\
S^{2k-n} &  }$?
\item Does there exists a lift $\SelectTips{cm}{}
\xymatrix{
 & S^{n-2k} \ar[d]^{x} \ar@{.>}[dl]\\
\bar L_{-2k}^\infty  \ar[r]^{\bar{t}_{-2k}} & S^{-2k} }$?
\end{itemize}

Both problems can be filtered by using the skeletal filtrations of the lens spectra.  It is useful to be explicit about this.

For the extension problem, one has an Atiyah--Hirzebruch spectral sequence
\begin{equation}\label{eqn:AHSS-1}
    E_1^{s,t} = \pi_t(S^0) \Rightarrow \pi^{s-t} (L^\infty_{2k}),
\end{equation}
with $s \geq 2k$.
Given $x \in \pi_t(S^0)$, we write $x[s]$ for the corresponding element of $E_1^{s,t}$.  

\begin{lemma}\label{lem:AHSS1}  Given $x \in \pi_n(S^0)$, there exists an extension $\SelectTips{cm}{}
\xymatrix{
 S^{2k} \ar[r]^{i_{2k}} \ar[d]^-{x} & L_{2k}^\infty \ar@{.>}[dl] \\
S^{2k-n} &  }$
if and only if $x[2k]$ is a permanent cycle in the Atiyah--Hirzebruch spectral sequence converging to $\pi^*(L_{2k}^{\infty})$.
\end{lemma}

For the lifting problem, it is useful to slightly reformulate things. Let $\bar L_{-2k-1}^\infty$ denote the cofiber of $S^{-1} \rightarrow L_{-2k-1}^\infty$, so that there is a cofibration sequence
$$ S^{-2k-1} \xrightarrow{\bar i_{-2k-1}} \bar L_{-2k-1}^\infty \rightarrow \bar L_{-2k}^\infty \xrightarrow{\bar t_{-2k}} S^{-2k} \xrightarrow{\Sigma \bar i_{-2k-1}} \Sigma \bar L_{-2k-1}^\infty.$$

\begin{lemma}  \label{null lemma} An element $x \in \pi_n(S^0)$ factors through $\bar t_{-2k}$ if and only if the composite $$S^{n-2k-1} \xrightarrow{x} S^{-2k-1}  \xrightarrow{\bar i_{-2k-1}} \bar L_{-2k-1}^\infty$$ is null.
\end{lemma} 

To study this, one has an Atiyah--Hirzebruch spectral sequence
\begin{equation}\label{eqn:AHSS-1}
    E^1_{s,t} = \pi_t(S^0) \Rightarrow \pi_{s+t} (\bar L^\infty_{-2k-1})
\end{equation}
with $s\geq -2k-1$ and $s \neq -1$.
Given $x \in \pi_t(S^0)$, we write $x[s]$ for the corresponding element of $E_1^{s,t}$.  

\begin{lemma}\label{lem:AHSS2}  Given a nonzero $x \in \pi_n(S^0)$, there exists a lift
$\SelectTips{cm}{}
\xymatrix{
 & S^{n-2k} \ar[d]^{x} \ar@{.>}[dl]\\
\bar L_{-2k}^\infty  \ar[r]^{\bar{t}_{-2k}} & S^{-2k} }$
if and only if $x[-2k-1]$ is in the image of a differential in the Atiyah--Hirzebruch spectral sequence converging to $\pi_*(\bar L^{\infty}_{-2k-1})$.  Furthermore, a sufficient condition for such a lifting to exist is that $x[-2k-1]$ is in the image of a differential in the Atiyah--Hirzebruch spectral sequence converging to $\pi_*(L^{\infty}_{-2k-1})$.
\end{lemma}

The last sentence holds because factoring $x$ through $t_{-2k}$ implies that it factors through $\bar t_{-2k}$.

\begin{remark}  Though our extension and lifting problems here are equivalent by Theorem \ref{equi nonequi thm}, these two filtrations of these problems are not!

\end{remark}

\section{Further properties of lens spectra}

We will need more facts about lens spectra in our applications. In particular, we will need to make use of a comparison of our spectra $L^{\infty}_{2k}$ to analogous spectra associated to $\mathbb C P^{\infty}$, and that they have compatible splittings into $p-1$ wedge summands after $p$-completion.

\subsection{Thom spectra associated to $\mathbb C P^{\infty}$}

Let $\nu$ be the canonical $1$-dimensional complex representation of $S^1$. Note that $\res^{S^1}_{C_p}\nu = \lambda$.

\begin{definition}  Given $k \in \mathbb Z$, let $\mathbb C P^{\infty}_{k} = ES^1_+ \wedge_{S^1}S^{k\nu}$.  Then let $Y^{\infty}_{2k+1}$ denote the fiber (in the cateogry of spectra) of the evident map $L^{\infty}_{2k} \rightarrow \mathbb C P^{\infty}_{k}$.
\end{definition}

\begin{example}  The map $BC_p \rightarrow \mathbb C P^{\infty}$ identifies as the circle bundle associated to  the complex line bundle $ES^1 \times_{S^1} \nu^{\otimes p} \rightarrow BS^1$.  It follows that $Y^{\infty}_1$ is one desuspension of the Thom space of this bundle.
\end{example}

We will need to understand how the cofibration sequence 
$$Y^{\infty}_{2k+1} \rightarrow L^{\infty}_{2k} \rightarrow \mathbb C P^{\infty}_{k}$$
behaves in (co)homology with both $\mathbb Z_p$ and $\mathbb Z/p$ coefficients. 

It is standard that the map of rings $H^*(\mathbb C P^{\infty};\mathbb Z_p) \rightarrow H^*(BC_p;\mathbb Z_p)$ identifies with the quotient map
$ \mathbb Z_p[y] \rightarrow \mathbb Z_p[y]/(py)$,
where $y$ has degree 2.  

From this, one can easily deduce that the map $H^*(\mathbb C P^{\infty};\mathbb Z/p) \rightarrow H^*(BC_p;\mathbb Z/p)$ identifies with the inclusion of algebras
$ \mathbb Z/p[y] \rightarrow \mathbb Z_p[y] \otimes \Lambda^*(x)$, where $x$ has degree 1.  Cohomology operations are determined by $\beta(x) = y$ and $\mathcal \mathcal{P}^1(y) = y^p$.

Using this information and the Thom isomorphism, one can deduce the following.

\begin{theorem} \label{homology theorem}  For all $k \in \mathbb Z$ and $e \in \{0, 1\}$, we have
\begin{equation*}
H_n(\mathbb C P^{\infty}_{k};\mathbb Z_p) \simeq H_{n+1}( Y^{\infty}_{2k+1};\mathbb Z_p) \simeq 
\begin{cases}
\mathbb Z_p & \text{if } n = 2l, l \geq k, \\ 0 & \text{otherwise},
\end{cases}
\end{equation*}
 and
 \begin{equation*}
H_n(L^{\infty}_{2k+e};\mathbb Z_p) \simeq 
\begin{cases}
\mathbb Z_p & \text{if } e=0 {\text{ and }} n = 2k, \\ \mathbb Z/p & \text{if } n \text{ is odd and } n \geq 2k+e, \\ 0 & \text{otherwise}.
\end{cases}
\end{equation*}
The map $L^{\infty}_{2k} \rightarrow \mathbb C P^{\infty}_{k}$ induces an isomorphism 
$ H_{2k}(L^{\infty}_{2k};\mathbb Z_p) \xrightarrow{\sim} H_{2k}(\mathbb C P^{\infty}_{k};\mathbb Z_p)$,
and, for all $l\geq k$, the cofibration sequence $Y^{\infty}_{2k+1} \rightarrow L^{\infty}_{2k} \rightarrow \mathbb C P^{\infty}_{k}$ induces a short exact sequence
$$0 \rightarrow H_{2l+2}(\mathbb C P^{\infty}_{k};\mathbb Z_p) \rightarrow H_{2l+1}(Y^{\infty}_{2k+1};\mathbb Z_p) \rightarrow H_{2l+1}(L^{\infty}_{2k};\mathbb Z_p)\rightarrow 0$$
identifying with
$0 \rightarrow \mathbb Z_p \xrightarrow{p} \mathbb Z_p \rightarrow \mathbb Z/p \rightarrow 0$.
\end{theorem}

Relevant to our lifting question as reformulated in Lemma \ref{null lemma}, we have the following.

\begin{cor} \label{factorization corollary} The bottom cell map $i_{-2k-1}: S^{-2k-1} \rightarrow L_{-2k-1}^{\infty}$ factors through the composite $Y^{\infty}_{-2k-1} \rightarrow L^{\infty}_{-2k-2} \rightarrow L^{\infty}_{-2k-1}$.
\end{cor}
\begin{proof}  In homology in degree $-2k-1$, the composite has the form $\mathbb Z_p \twoheadrightarrow \mathbb Z/p \xrightarrow{\sim} \mathbb Z/p$.  But this is the Hurewicz dimension for the spectra $Y^{\infty}_{-2k-1}$ and $ L^{\infty}_{-2k-1}$.
\end{proof}

We record mod $p$ cohomology calculations next, complete with the action of the mod $p$ Steenrod algebra $\mathcal A_p$.

\begin{theorem} \label{mod p homology theorem}  
The cofibration sequence 
$Y^{\infty}_{2k+1} \rightarrow L^{\infty}_{2k} \rightarrow \mathbb C P^{\infty}_{k}$
induces a short exact sequence of $\mathcal A_p$--modules
$$0 \rightarrow H^*(\mathbb C P^{\infty}_{k};\mathbb Z/p) \rightarrow H^*(L^{\infty}_{2k}; \mathbb Z/p) \rightarrow  H^*(Y^{\infty}_{2k+1}; \mathbb Z/p) \rightarrow 0.$$
There are isomorphisms $$H^*(\mathbb C P^{\infty}_{k}; \mathbb Z/p) \cong \mathbb Z/p[y] \cdot y^{k}, \text{\hspace{.1in}} H^*(L^{\infty}_{2k}; \mathbb Z/p) \cong (\mathbb Z/p[y] \otimes \Lambda^*(x))\cdot y^{k}, \text{ and }$$ $$ H^*(Y^{\infty}_{2k+1}; \mathbb Z/p) \cong \mathbb Z/p[y] \cdot xy^{k},$$  with Steenrod operations given by 
$ \beta(xy^l) = y^{l+1}$ and $\mathcal P^i(y^l) = \binom{l}{i}y^{l+(p-1)i}$,
where $\binom{l}{i} = l(l-1) \cdots (l-i+1)/i! \mod p$.

\end{theorem}

\begin{example}\label{exm:Steenrod}

We will use the following facts in our applications. 

\begin{enumerate}

\item $\beta$ acts nontrivially on the generator of $H^i(L^\infty_k;\mathbb{Z}/p)$ if and only if $i$ is odd. Since $\beta$ detects multiplication by $p$, this implies that for all $2i-1 \geq k$, the $2i$-cell is attached to the $(2i-1)$-cell by a degree $p$ attaching map. 

\item $\mathcal{P}^1$ acts nontrivially on the generator of $H^i(L^\infty_k;\mathbb{Z}/p)$ if and only if $i \not\equiv 0,1 \mod 2p$. The solution to the odd-primary Hopf invariant one problem shows that $\mathcal{P}^1$ detects $\alpha_1$, so the $(i+2p-2)$-cell is attached to the $i$-cell via $\alpha_1$ for $i \not\equiv 0,1 \mod 2p$ with $i \geq k$. 

\item $\mathcal{P}^p(y^{-(p-1)(p-1)}) = y^{p-1}$. 

\end{enumerate}
\end{example}

\subsection{James Periodicity}  We will make use of the following periodicity theorems.

\begin{prop}[{\cite[Sec. V.2]{BMMS86}}]\label{prop:JamesPeriodicity}
 For all $k \in \mathbb{Z}$, $r \geq 0$, and $e \in \{0,1\}$, there is an equivalence of spectra
$$\Sigma^{2s}L^{2k+r}_{2k+e} \simeq L^{2(k+s)+r}_{2(k+s)+e}$$
for all $s \in \mathbb{Z}$ divisible by $p^{\lfloor \frac{r}{2p-2} \rfloor}$. 
\end{prop}

\begin{cor} \label{james periodicity cor}  $t_{2s}: L_{2s}^{2s+r} \rightarrow S^{2s}$ is the $(2s)^{th}$ suspension of $t_0: L_0^{r} \rightarrow S^0$ if $s$ is divisible by $p^{\lfloor \frac{r+2}{2p-2} \rfloor}$.
\end{cor}
\begin{proof}  The map $t_0$ fits into the cofibration sequence $L_{-1}^r \rightarrow L_0^r \xrightarrow{t_0} S^0$, so the corollary follows by applying the proposition to $L_{-1}^r = L_{-2+1}^{-2+(r+2)}$.
    
\end{proof}

\begin{prop}[{\cite{FG73}}]\label{prop: complex periodicity}
For all $n \geq 0$, there is a number $M_n$ divisible by $p^{\lfloor \frac{2n}{2p-2} \rfloor}$ such that 
for all $k \in \mathbb{Z}$, there is an equivalence of spectra
$$\Sigma^{2s}\mathbb C P^{k+n}_{k} \simeq \mathbb C P^{k+s+n}_{k+s}$$
for all $s \in \mathbb{Z}$ divisible by ${M_n}$. 
\end{prop}
(We will not need the exact value of $M_n$.)

\subsection{Stable splittings}  

The spectra $L_{2k}^{\infty}$ and, once completed at $p$, $\mathbb C P^{\infty}_{k}$, stably split into wedges of $p-1$ wedge summands. These splittings are compatible with each other, and this induces a similar decomposition of $Y_{2k+1}^{\infty}$.  In this subsection we explain this.  (We recall here that all spectra are assumed to be $p$-complete.)

The starting point is that the natural actions of $\mathbb Z/(p-1) = GL_1(\mathbb Z/p)$ on $\mathbb Z/p$ lifts to an action on $\mathbb Z_p$. More precisely, the sequence
$$ 0 \rightarrow \mathbb Z_p \xrightarrow{p} \mathbb Z_p \rightarrow \mathbb Z/p \rightarrow 0$$
can be viewed as a short exact sequence of $\mathbb Z/(p-1)$-modules. 

This induces a fibration sequence
$$ K(\mathbb Z/p, 1) \rightarrow K(\mathbb Z_p,2) \rightarrow K(\mathbb Z_p,2)$$
of $\mathbb Z/(p-1)$-spaces.  Taking the suspension spectrum (with disjoint basepoint) of the first map here gives us a model for the map
$$ L_0^{\infty} \rightarrow \mathbb C P^{\infty}_{0}$$
equipped with an action of the group $\mathbb Z/(p-1)$ in the stable homotopy category.  

\begin{construction} (cf. \cite{McGibbon1981} and \cite{HK88})  For $i=0, \dots, p-2$, let $\mathbb Z_p(i)$ denote the $i$th tensor product of the $\mathbb Z/(p-1)$-module $\mathbb Z_p$. There is a ring isomorphism
$\mathbb{Z}_p[\mathbb{Z}/(p-1)] \cong \mathbb Z_p(0) \times \dots \times \mathbb Z_p(p-2)$ and a corresponding decomposition $1 = e(0) + \dots + e(p-2)$ into orthogonal idempotents.  This induces a natural wedge decomposition
$$ X \simeq e(0)X \vee \dots \vee e(p-2)X$$
for all spectra $X$ equipped with an action of $\mathbb Z/(p-1)$, with $e(i)X$ defined by Brown representability so that $[Y,e(i)X] \simeq e(i)[Y,X]$ for all $Y$.
\end{construction}

\begin{definition}\label{def:splitting}  
For $i = 0, \dots, p-2$, let $L_0^{\infty}(i) = e(i)L_0^{\infty}$, $\mathbb C P_0^{\infty}(i) = e(i)\mathbb C P_0^{\infty}$, and then let $Y^{\infty}_1(i)$ be the fiber of the map $L_0^{\infty}(i) \rightarrow  \mathbb C P_0^{\infty}(i)$.   
\end{definition}

It is useful notationally to view the index `$i$' here as an element in $\mathbb Z/(p-1)$, so that $L_0^{\infty}(i) = L_0^{\infty}(j)$ if $i \equiv j \mod (p-1)$.

\begin{example}  There is an equivalence of $p$-complete spectra $L_0^{\infty}(0) \simeq B\Sigma_{p+}$.
\end{example}

The behavior of these decompositions is easily recorded in homology, leading to an understanding of the cell structure of these spectra. 

\begin{prop}  $L_0^{\infty}(i)$ has one cell in each degree congruent to $2i$ or $2i-1$ mod $2p-2$, $\mathbb C P_0^{\infty}(i)$ has one cell in each degree congruent to $2i$ mod $2p-2$, and $Y_1^{\infty}(i)$ has one cell in each degree congruent to $2i-1$ mod $2p-2$.   
\end{prop}

We want to extend our compatible decompositions of $L_0^{\infty}$ and $\mathbb C P^{\infty}_0$ to $L_{2k}^{\infty}$ and $\mathbb C P^{\infty}_k$ for all $k$, and then define $Y_{2k+1}^{\infty}(i)$ to be the fiber of $L_{2k}^{\infty}(i) \rightarrow \mathbb C P^{\infty}_k(i)$.  We do this in a slightly \emph{ad hoc} way.

If $k>0$, we let $L_{2k}^{\infty}(i)$ be the cofiber of $L_0^{2k-1}(i) \rightarrow L_0^{\infty}(i)$, and similarly define $\mathbb C P^{\infty}_k(i)$.

For $k<0$, we use James periodicity as follows.  Fix $n$ and let $s$ be a multiple of $M_n$ such that $k+s \geq 0$, where $M_n$ is as in Proposition \ref{prop: complex periodicity}.  Then, for $e \in \{0,1\}$, define $L_{2k+e}^{2k+2n}(i)$ by
$$ L_{2k+e}^{2k+2n}(i) = \Sigma^{-2s} L_{2(k+s) +e}^{2(k+ s)+ 2n}(i+s),$$
define $\mathbb C P^{\infty}_k(i)$ by 
$$\mathbb C P_{k}^{k+n}(i) = \Sigma^{-2s} \mathbb C P_{k+s}^{k+ s+ n}(i+s),$$
and then define $Y_{2k+1}^{2k+2n}(i)$ to be the fiber of the map
$L_{2k}^{2k+2n}(i) \rightarrow \mathbb C P^{k+n}_k(i)$.

It is not hard to see that these constructions can be made compatible as $n$ varies, and we define $\displaystyle L_{2k+e}^{\infty}(i) = \colim_n L_{2k+e}^{2k+2n}(i)$, $\displaystyle \mathbb C P_{2k+e}^{\infty}(i) = \colim_n \mathbb C P_{2k}^{2k+2n}(i)$, and $ \displaystyle Y_{2k+1}^{\infty}(i) = \colim_n Y_{2k+1}^{2k+2n}(i)$.

\begin{figure}
    \includegraphics[scale=.65]{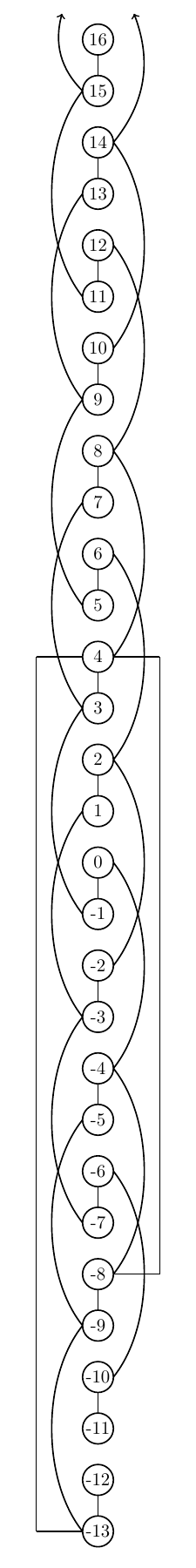}
    \includegraphics[scale=.65]{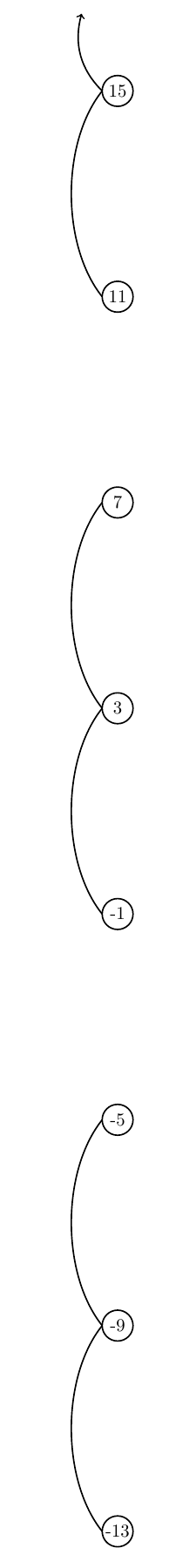}
    \includegraphics[scale=.65]{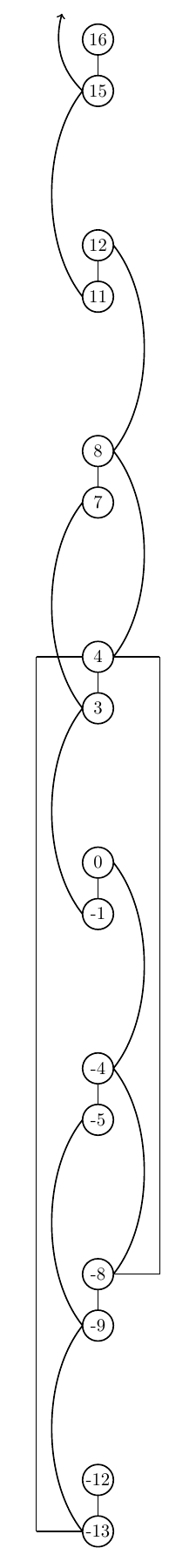}
    \includegraphics[scale=.65]{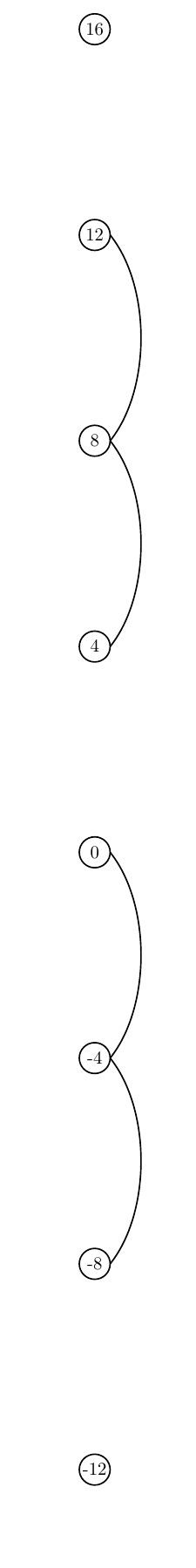}
    \caption{The $16$-skeleta of the spectra $L^\infty_{-13}$, $Y^\infty_{-13}(-1)$, $L_{-13}^\infty(0)$, and $\mathbb{C}P_{-6}(0)$ when $p=3$, displayed from left to right. Short vertical lines represent nontrivial actions of the Bockstein and curved lines represent nontrivial $\mathcal{P}^1$ actions. The edge from $-8$ to $4$ represents a nontrivial $\mathcal{P}^3$-action and the edge from $-13$ to $4$ represents a nontrivial $Q_2$-action.}\label{Fig:A-modules}
\end{figure}

From our constructions, we see that we can refine the factorization of Corollary \ref{factorization corollary}.

\begin{lemma}  There is a commutative diagram
\begin{equation*}
\SelectTips{cm}{}
\xymatrix{
 & Y_{-2k-1}^{\infty}(-k) \ar[d] \ar[r] & Y_{-2k-1}^{\infty} \ar[d] \\
S^{-2k-1}  \ar[r] \ar[ur]& L_{-2k-1}^{\infty}(-k) \ar[r]& L_{-2k-1}^{\infty} }
\end{equation*}
with the bottom composite equal to $i_{-2k-1}$.   
\end{lemma}

This allows us to refine Lemma \ref{lem:AHSS2}.

\begin{prop}\label{better prop:AHSS}  Given a nonzero $x \in \pi_n(S^0)$, there exists a lift
$\SelectTips{cm}{}
\xymatrix{
 & S^{n-2k} \ar[d]^{x} \ar@{.>}[dl]\\
\bar L_{-2k}^\infty  \ar[r]^{\bar{t}_{-2k}} & S^{-2k} }$

\noindent if $x[-2k-1]$ is in the image of a differential in the Atiyah--Hirzebruch spectral sequence converging to $\pi_*(Y^{\infty}_{-2k-1}(-k))$.
\end{prop}

\section{Background from nonequivariant stable homotopy theory}

Let $p$ be an odd prime and let $q = 2p-2$. In this section we recall background on the stable homotopy groups of spheres which will be useful for our applications. 

\subsection{Image of $J$ and low-dimensional stable stems}\label{SS:imJ}

The image of the $J$-homomorphism $J_n: \pi_n(O) \to \pi_n(S^0)$ is zero if $n \not\equiv -1 \mod q$. If $n = p^i s q - 1$ with $(p,s) = 1$, then $\im(J_n) \cong \mathbb{Z}/p^{i+1}$. We write $\bar{\alpha}_n$ for the generator of $\im(J_n)$ and $\alpha_n$ for a $p$-torsion element in the same group, unique up to multiplication by a unit. 

For $0< n < (p+1)q-2p$, we have $\coker(J_n) = 0$. That is, the only nontrivial elements in the $p$-local stable stems up to dimension $2p^2-2p-3$ are the powers of $p \in \pi_0(S^0)$ and elements in the image of $J$.

\subsection{Type $n$ finite complexes and $v_n$-self-maps}

For $n \geq 1$, let $K(n)$ denote the $n$th Morava K-theory with coefficients $K(n)_* \cong \mathbb{F}_p[v_n^{\pm 1}]$, $|v_n| = 2p^n-2$. We let $K(0) = H\mathbb{Q}$ be the rational Eilenberg--MacLane spectrum and make the convention $v_0 = p$. 

A stable finite complex $X$ is \emph{type n} if $K(m)_*(X) = 0$ for $m<n$ and $K(n)_*(X) \neq 0$. A \emph{$v_n$-self-map} is a map $v: \Sigma^{i(2p^n-2)} X \to X$ that induces an isomorphism on $K(n)$-homology, and is nilpotent on $K(m)$-homology for $m \neq n$. If this $K(n)_*$-isomorphism is given by multiplication by $v_n^i$, then we say $v$ is a $v_n^i$-self-map. The periodicity theorem of Hopkins--Smith \cite{HS98} implies that every type n finite complex admits a $v_n^i$-self-map for some $i>0$. 

\subsection{Greek letter construction}

The following construction is a standard way of producing infinite families of elements in the stable homotopy groups of spheres \cite{MRW77}. 

\begin{construction}[Greek letter construction]
A generalized Moore spectrum is the spectrum $X= S/(v_0^{i_0}, v_1^{i_1}, \ldots, v_{n-1}^{i_{n-1}})$ obtained from $S^0$ by taking iterated cofibers of $v_m^{i_m}$-self-maps for $m=0, \dots, (n-1)$. It has bottom cell of dimension 0 and top cell of dimension $\displaystyle d = n + \sum_{m=0}^{n-1} i_m(2p^m-2)$.  If $X$ then admits a $v_n^{i_n}$-self-map $v$, we define \emph{$n$th Greek letter elements} as the composites
$$\alpha^{(n)}_{i_nt/i_{n-1},\ldots,i_0}: S^{ti_n(2p^n-2)} \xrightarrow{\Sigma^{ti_n(2p^n-2)}i} \Sigma^{ti_n(2p^n-2)}X \xrightarrow{v^t}  X \xrightarrow{c} S^d$$
where $i$ is the inclusion of the bottom cell and $c$ is the projection onto the top cell. 
\end{construction}

\begin{example}[Primary $\alpha$-family]
Let $p \geq 3$ and let $X = S/p$ be the mod $p$ Moore spectrum. Toda \cite{Tod62} showed that $X$ admits a $v_1^1$-self-map $v: \Sigma^q X \to X$. The resulting Greek letter elements $\{\alpha_t\}_{t \geq 1}$ are the \emph{primary $\alpha$-family}. These are the $p$-torsion elements in the image of $J$ in degree $tq-1$ denoted the the same way earlier in this section.  
\end{example}

\begin{example}[Primary $\beta$-family]\label{exm:beta_t}
Let $p \geq 5$ and let $V(1) = S/(p,v_1)$ be the first \emph{generalized Moore spectrum}. Then $V(1)$ admits a $v_2^1$-self-map $v: \Sigma^{2p^2-2}V(1) \to  V(1)$ by \cite{Smi77}. The \emph{primary $\beta$-family} $\{\beta_t\}_{t \geq 1} $ is represented by the composites
$$\beta_t: S^{t(2p^2-2)} \xrightarrow{i} \Sigma^{t(2p^2-2)}V(1) \xrightarrow{v^t} V(1) \xrightarrow{c} S^{2p}.$$
The element $\beta_t$ is nonzero for all $t \geq 1$. 
\end{example}

\begin{remark}[Low-dimensional $p$-local stable stems]\label{rmk:low-dims}
    For $p \geq 5$, the $p$-local stable stems in dimension less than $2p^3-2p^2+2p-5$ consist of products of $p \in \pi_0(S^0)$, elements in the image of $J$ (Section \ref{SS:imJ}), and elements in the primary $\beta$-family. The first element not of this form is the unique element in the Toda bracket $\langle \alpha_1, \alpha_1, \beta_1^p\rangle$ (denoted $\underline{2} \beta_1^p$ in \cite{Rav86}). 
\end{remark}

%start commenting out
\iffalse
%moved to final section

\subsection{$v_n$-families}

Not all periodic families in the stable homotopy groups of spheres can be produced using the Greek letter construction. We introduce the following generalization which will be used in Section \ref{SS:asymptotic}.

\begin{definition}[$v_n$-families]\label{Def:vnFamily}
A sequence of elements in the stable stems, $\{x_m\}_{m \geq 0} \subseteq \pi_*(S^0)$, is a \emph{$v_n$-family} if there exists a type $n$ finite complex $X$ with $v_n$-self-map $v: X \to \Sigma^{-k}X$, an element $a \in \pi_sX$, and an element $b \in \pi^tX$, such that for all $m \geq 0$, the following diagram commutes:
\[
\begin{tikzcd}
S^s \arrow{r}{x_m} \arrow[swap,"a",d] & S^{t-km} \\
X \arrow{r}{v^m} & \Sigma^{-km}X \arrow[swap,"\Sigma^{-km}b",u]
\end{tikzcd}
\]
We say a $v_n$-family $\{x_m\}_{m \geq 0}$ is \emph{nonvanishing} if $x_m \neq 0$ for all $m \geq 0$. 
\end{definition}

\begin{remark}
Temporarily working at the prime $p=2$, it is easy to find a nontrivial $v_1$-family which cannot be constructed using the Greek letter construction. Let $\tilde{\eta} \in \pi_2 S/2$ be a lift of the first Hopf invariant one map $\eta \in \pi_1(S^0)$ to the top cell of $S/2$. The composite
$$S^2 \xrightarrow{\tilde{\eta}} S/2 \xrightarrow{v_1^{4m}} \Sigma^{-8m} S/2 \xrightarrow{p} S^{1-8m}$$
represents Adams' element $\mu_{8m+1} \in \pi_{8m+1}(S^0)$. However, degree considerations show that this family cannot possibly be obtained through the Greek letter construction. 
\end{remark}

\fi
%end commenting out

\subsection{Topological modular forms}\label{SS:tmf-recall}

We will use \emph{connective topological modular forms}, denoted $\tmf$, to obstruct certain $C_3$-actions on exotic spheres below. The construction of $\tmf$ is too involved to recall here, so we refer to \cite{DFHH14} for details and simply summarize the properties we will need below. 

As $\tmf$ is a ring spectrum, there is a Hurewicz homomorphism
$$h: \pi_*(S^0) \to \tmf_*(S^0).$$
The homomorphism is an isomorphism for $*=0$. Localized at primes $p \geq 5$, the homomorphism is trivial in positive degrees. The images localized at $p=2$ and $p=3$ were computed in \cite{BMQ23} and \cite{BS23}, respectively. We will only use the computation at $p=3$, so for the rest of this subsection, we focus on that case. 

The homotopy groups $(\tmf_*)_{(3)}$ appear in \cite[Thm. 6.1]{BS23}. The generators are $3 \in \tmf_0$, $\alpha \in \tmf_3$, $c_4 \in \tmf_8$, $\beta \in \tmf_{10}$, $c_6 \in \tmf_{12}$, $3\Delta \in \tmf_{24}$, $3\Delta^2 \in \tmf_{48}$, $\Delta^3 \in \tmf_{72}$. 

There are many relations between these elements. The most important for our purposes are the Toda brackets $\beta \in \langle \alpha_1, \alpha_1, \alpha \rangle$ (cf. \cite[Eqn. 5.1]{Bau08}), $b \in \langle \beta_1^2, \alpha_1, \alpha_1 \rangle$ (\cite[Sec. 6]{Bau08}), and similar brackets which can be obtained through standard juggling techniques.

The image of the $3$-local Hurewicz homomorphism  is described in \cite[Thm. 6.5]{BS23}. For example, the family of elements $\{\Delta^{6t}\beta\}_{t \geq 1} \subset \tmf_*$ lifts to a family of $\beta$-elements $\{\beta_{9t+1}\}_{t \geq 1} \subset \pi_*(S^0)$. Many other $\Delta^6$-periodic families in $\tmf_*$ also lift to $v_2^9$-periodic families in $\pi_*(S^0)$.

\section{Applications}\label{Sec:Appl}

\subsection{Low-dimensional examples for $p=3$}\label{SS:CpLowDim}

Hou and Zhang \cite{HZ25} computed the spoke-graded $C_3$-equivariant stable stems in a range. Their computations allow us to understand smooth $C_3$-actions on some low-dimensional exotic spheres. Recall that the first three elements in the positive-dimensional $3$-local stable stems which are not in the image of $J$ are $\beta_1 \in \pi_{10}(S^0)_{(3)}$, $\alpha_1 \beta_1 \in \pi_{13}(S^0)_{(3)}$, and $\beta_1^2 \in \pi_{20}(S^0)_{(3)}$. 

\begin{theorem}\label{thm: low dim obstructions}
Let $\Sigma$ be an exotic $n$-sphere.  \
\begin{enumerate}
\item If $PT_3(\Sigma) = [\beta_1]$, then $\Sigma$ admits a smooth nontrivial $C_3$-action with fixed points of codimension $6$. No other  codimensions can occur. 

\item If $PT_3(\Sigma) = [\alpha_1 \beta_1]$, then $\Sigma$ admits smooth nontrivial $C_3$-actions with fixed points of codimensions $2$, $6$, $8$, and $12$. No other  codimensions can occur. 

\item If $PT_3(\Sigma) = [\beta_1^2]$, then $\Sigma$ admits smooth nontrivial $C_3$-actions with fixed points of codimensions $6$, $12$, and $18$. No other  codimensions can occur. 
\end{enumerate}

\end{theorem}

\begin{proof}
The proposition follows from the Atiyah--Hirzebruch spectral sequence computations in \cite{HZCharts} together with Theorems \ref{thm: obstructing actions} and \ref{thm: detection by stable homotopy} and Lemmas \ref{lem:AHSS1} and \ref{lem:AHSS2}. We only give the proof for when $PT_3(\Sigma) = [\beta_1]$ since the other cases are similar. The existence of a $C_3$-action with codimension $6$ fixed points follows from the differential 
$$d_8(\alpha_1[1]) = \beta_1[-7]$$
in the Atiyah--Hirzebruch spectral sequence for $\bar{L}^\infty_{-7}$. On the other hand, $\beta_1[-3]$, $\beta_1[-5]$, $\beta_1[-9]$, and $\beta_1[-11]$ are not the targets of differentials in the Atiyah--Hirzebruch spectral sequences for $\bar{L}^\infty_{-3}$, $\bar{L}^\infty_{-5}$, $\bar{L}^\infty_{-9}$, and $\bar{L}^\infty_{-11}$, respectively. Thus we rule out codimension $2$, $4$, $8$, and $10$ fixed points. 
\end{proof}

\subsection{Codimension restrictions for $p=3$ from topological modular forms}\label{SS:tmf}

Suppose $\Sigma$ is an exotic $n$-sphere with $PT_3(\Sigma) = [x] \in \coker(J_n)_{(3)}$. As in Lemma \ref{null lemma}, if
\begin{equation}\label{eqn:bari-alpha}
    S^{n-2k-1} \xrightarrow{x} S^{-2k-1} \xrightarrow{\bar{i}_{-2k-1}} \bar{L}^\infty_{-2k-1}
\end{equation}
is nonzero, then $x$ does not lift along $\bar{t}_{-2k}$, and thus $\Sigma$ does not admit a smooth $C_p$-action with fixed set of codimension $2k$ by Theorem \ref{thm: obstructing actions}. 

We will use connective topological modular forms $\tmf$ (Section \ref{SS:tmf-recall}) to prove the nontriviality of \eqref{eqn:bari-alpha} for certain $x$ and $k$. More precisely, we will prove that the composite
\begin{equation}\label{eqn:h-bari-alpha}
S^{n-2k-1} \xrightarrow{x} S^{-2k-1} \xrightarrow{\bar{i}_{-2k-1}} \bar{L}^\infty_{-2k-1} \xrightarrow{h} \tmf \wedge \bar{L}^\infty_{-2k-1}
\end{equation}
is nontrivial for certain $x$ and $k$ by showing that the class $h(x)[-2k-1]$ survives in the Atiyah--Hirzebruch spectral sequence 
$$E^1 = \bigoplus_{s \neq -1 \geq -2k-1} \bigoplus_{t \in \mathbb{Z}} \tmf_t S^s \Rightarrow \tmf_{t+s} \bar{L}^\infty_{-2k-1}$$
converging to $\tmf_*\bar{L}^\infty_{-2k-1}$. 

\begin{figure}
\includegraphics[scale=.7]{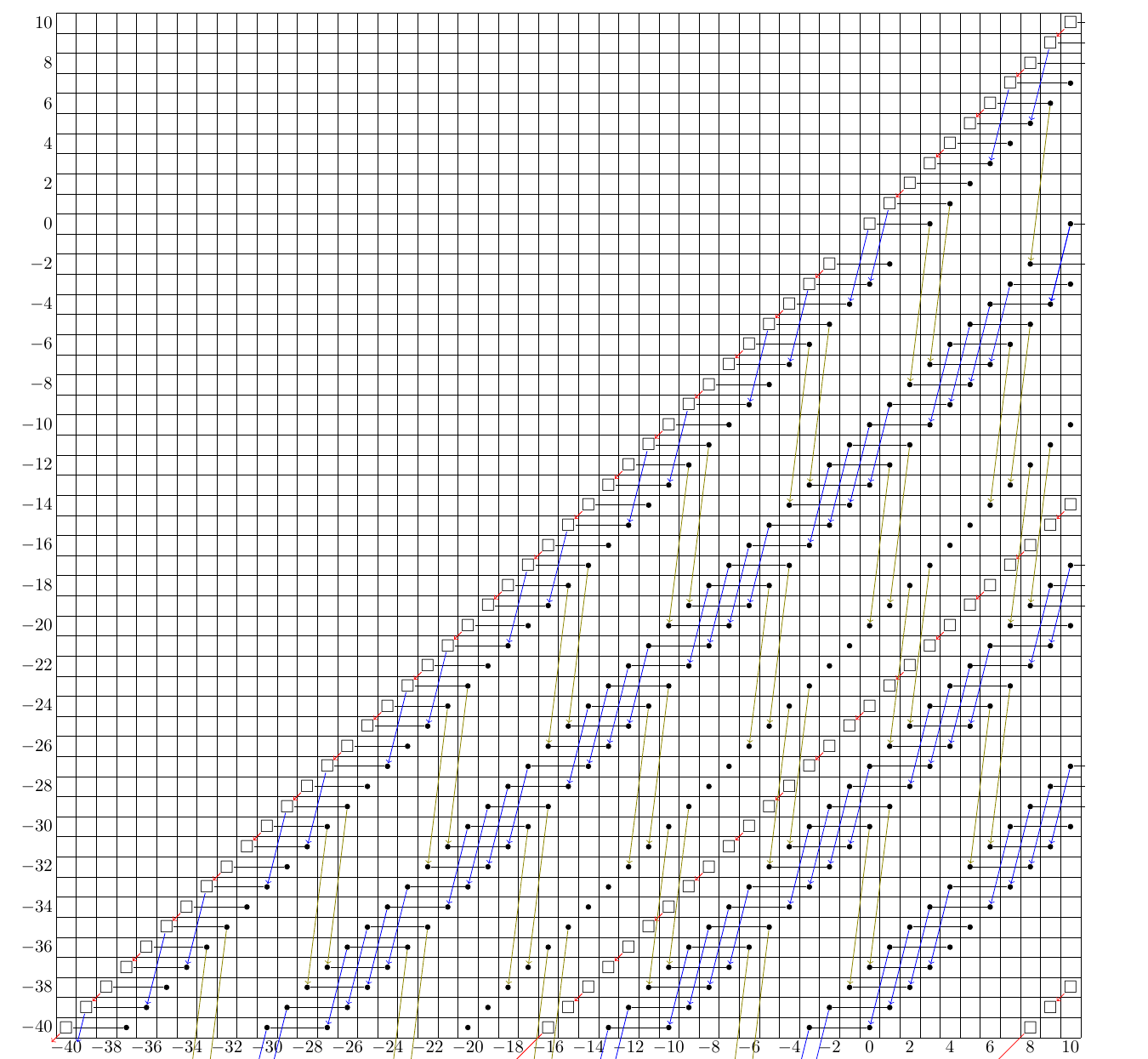}
\caption{The $d_k$-differentials in the $\tmf$-based Atiyah--Hirzebruch spectral sequence converging to $\tmf_*\bar{L}^\infty_{-\infty}$ for $k \leq 8$.}\label{Fig:AHSS}
\end{figure}

Computations similar to those of \cite{BQ26,HZ25} allow us to compute the $E^9$-term of this spectral sequence for all $k \in \mathbb{Z}$. The computation for $\bar{L}^\infty_{-\infty}$ is depicted in a range in Figure \ref{Fig:AHSS}. We suppress classes divisible by $c_4$ and $c_6$ as these do not interact with other classes and have trivial Hurewicz image. We now explain where the differentials come from and how to deduce the computation outside the depicted range. 

There are $d_1$-differentials
$$d_1(y[s]) = 3y[s-1]$$
for all $s \equiv 0 \mod 2$, $s \neq 0$, detected by the nontrivial action of the Bockstein on the odd-degree generators of $H^*(\bar{L}^\infty_{-2k-1})$ (Example \ref{exm:Steenrod}(1)). There are then $d_4$-differentials
$$d_4(y[s]) = \alpha y[s-4]$$
for $s \equiv 0,1,2,3 \mod 6$, $s \neq 3$, detected by the nontrivial action of $\mathcal{P}^1$ on $H^*(\bar{L}^\infty_{-2k-1})$ (Example \ref{exm:Steenrod}(2)). Finally, there are $d_8$-differentials
$$d_8(y[s]) = \langle \alpha, \alpha, y \rangle[s-8]$$
for $s \equiv 0,1 \mod 6$, $s \neq 7$, detected by pairs of nontrivial $\mathcal{P}^1$-actions on $H^*(\bar{L}^\infty_{-2k-1})$. There are potentially longer differentials (e.g., $d_{18}(\alpha[-22])$ could be  $\beta^2[-40]$), but all of these have target in even filtration. Since we are only interested in classes in odd filtration, we need not concern ourselves with their analysis.

If $h(x) \in \tmf_*$ is in the image of the Hurewicz homomorphism and the class $h(x)[-2k-1]$ survives to $E^\infty$, then the composite \eqref{eqn:bari-alpha} is nontrivial and thus any exotic sphere $\Sigma$ with $PT_3(\Sigma) = [x]$ cannot have a smooth $C_3$-action with fixed points of codimension $2k$. Belmont and Shimomura's computations \cite[Thm. 6.5]{BS23} give the following. 

\begin{theorem}\label{prop:tmf_res}
Let $\Sigma$ be an exotic sphere with $PT_3(\Sigma) = [x]$. For all $t \geq 0$:
\begin{enumerate}
\item If $x \in \{\beta_{9t+1}, \beta_{9t+6/3}, \beta_1\beta_{9t+1}, \beta_1 \beta_{9t+6/3}, \alpha_1 \beta_{9t+3/3},  \alpha_1 \beta_{9t+7} \}$, then the codimension of the fixed points of any smooth $C_3$-action on $\Sigma$ must be divisible by $6$.
\item If $x \in \{\alpha_1 \beta_{9t+1}, \alpha_1 \beta_{9t+6/3}, \beta_1^2 \beta_{9t+1}, \beta_1^2 \beta_{9t+6/3}, \beta_1^3 \beta_{9t+1},  \beta_1^3 \beta_{9t+6/3}\}$, then the codimension of the fixed points of any smooth $C_3$-action on $\Sigma$ cannot be congruent to $4 \mod 6$. 
\end{enumerate}
\end{theorem}

\begin{remark}
    Part (1) of Theorem \ref{prop:tmf_res}  follows alternatively by combining Theorem \ref{thm:schultz-codim-res} with \cite[Thm. 6.5]{BS23} and \cite[Thm. A]{CD26}. 
\end{remark}

\subsection{Schultz's codimension restrictions}\label{SS:Schultz}

\begin{theorem}[{cf. \cite[Thm. 4.18]{Sch75}}]\label{thm:schultz-codim-res}
    Let $\Sigma$ be an exotic $n$-sphere with $PT_p(\Sigma)=[x]$. Suppose $\alpha_1 \cdot x$ is not divisible by $p$ in $\pi_{n+2p-3}(S^0)$. If $\Sigma$ admits a smooth $C_p$-action, then the fixed set has dimension $2$ or codimension divisible by $2p$. If $p \equiv 3,5 \mod 8$, then the fixed set must have codimension divisible by $2p$. 
\end{theorem}

\begin{proof}
    Suppose $\Sigma$ admits a $C_p$-action with fixed set of codimension $2k$ not divisible by $2p$. By Theorem \ref{thm: obstructing actions}, there exists an extension of $x: S^{2k} \to S^{2k-n}$ over $L_{2k}^{2k+q}$. But the Steenrod operation $\mathcal{P}^1$ acts nontrivially on the generator of $H^{2k}(L^{2k+q}_{2k};\mathbb{Z}/p)$ since $2k$ is not divisible by $2p$ (Example \ref{exm:Steenrod}(2)), so the $(2k+q)$-cell is attached to the $2k$-cell by $\alpha_1$. This implies that $\alpha_1 \cdot x \neq 0$ factors through a null map, which is impossible. 
\end{proof}

\begin{remark}
    In \cite[Thm. 4.18]{Sch75}, Schultz proves a similar result involving divisibility in $\pi_*(F/O)$ instead of $\pi_*(S^0)$. Schultz's result also rules out fixed sets of dimension $2$ independent of the prime, even when the codimension is not divisible by $2p$. The proof is essentially the same as the proof of our result. 
\end{remark}

\begin{example}\label{Exm:beta9t3}
Inspecting \cite[Table A.3.4]{Rav86}, we see that the elements 
$$\beta_1 \in \pi_{10}(S^0), \quad \beta_1^2 \in \pi_{20}(S^0), \quad \beta_2 \in \pi_{26}(S^0), \quad \beta_1\beta_2 \in \pi_{36}(S^0), \quad \beta_1^2\beta_2 \in \pi_{46}(S^0), $$
$$\beta_2^2 \in \pi_{52}(S^0), \beta_1\beta_2^2 \in \pi_{62}(S^0), \quad \gamma_2 \in \pi_{81}(S^0), \quad \beta_{6/3}\in \pi_{82}(S^0), $$
$$\quad \beta_1 \gamma_2 \in \pi_{91}(S^0), \quad \beta_1\beta_{6/3} \in \pi_{92}(S^0), \quad \beta_1^2\gamma_2 \in \pi_{101}(S^0)$$
all have nontrivial products with $\alpha_1$, none of which are  divisible by $p$. We conclude the codimension of the fixed points of any $C_3$-action on any exotic sphere with these $3$-local Pontryagin--Thom invariants must be divisible by $6$. A similar inspection of \cite[Table A.3.5]{Rav86} gives dozens of examples in the $5$-local stable stems for which the codimension of the fixed points must be divisible by $10$. More generally, we have that $\beta_1 \in \pi_{2p^2-2p-2}(S^0)$ satisfies the hypotheses of the theorem for any odd prime $p$. 
\end{example}

\subsection{Realizing actions via divisibility}\label{SS:Rels}

Proposition \ref{prop: lee} implies that if a representative of $PT_p(\Sigma)$ is divisible by $p$, then $\Sigma$ admits a smooth nontrivial $C_p$-action. 

\begin{example}
Inspecting \cite[Table A.3.4]{Rav86}, we see that the elements 
$$\alpha_1\beta_3 \in \pi_{45}(S^0), \quad \alpha_1 \beta_1^2 \beta_2^2 \in \pi_{75}(S^0), \quad \alpha_1\beta_6 \in \pi_{93}(S^0)$$
are divisible by $3$ in the $3$-local stable stems. Thus any exotic sphere with Pontryagin--Thom invariant represented by any of these elements admits a $C_3$-action with fixed points of any even codimension. Similarly, inspecting \cite[Table A.3.5]{Rav86}, we see that the elements
$$\alpha_1 \beta_5 \in \pi_{237}(S^0), \quad \alpha_1 \beta_1^4 \beta_2 \beta_4 \in \pi_{427}(S^0), \quad \alpha_1 \beta_{10} \in \pi_{477}(S^0), $$
$$\alpha_1\beta_1\beta_3\beta_{10/5} \in \pi_{617}(S^0), \quad \alpha_1 \beta_{15} \in \pi_{717}(S^0)$$
are divisible by $5$ in the $5$-local stable stems. Thus any exotic sphere with Pontryagin--Thom invariant represented by any of these elements admits a $C_5$-action with fixed points of any even codimension. 
\end{example}

\begin{theorem}\label{thm: alpha action}
Let $\Sigma$ be an exotic $n$-sphere with $PT_p(\Sigma) = [x] \in \coker J_n$. If $x$ is divisible by $\alpha_1$, then $\Sigma$ admits a smooth nontrivial $C_p$-action. 
\end{theorem}

\begin{proof}

By Theorem \ref{thm: detection by stable homotopy} and  Lemma \ref{lem:AHSS2}, it suffices to show that $x[-2k-1]$ is the target of a differential in the Atiyah--Hirzebruch spectral sequence converging to $\pi_*L^\infty_{-2k-1}$ for some $\frac{n+1}{2} < 2k < n-2$. 

If $x \in \im(J_n)$, then $\Sigma$ is a bp-sphere and admits a smooth nontrivial $C_p$-action. Therefore it suffices (recall Section \ref{SS:imJ}) to consider the case $n \geq 2p^2-2p-2$. Thus we must show that, under our hypotheses on $x$, that there is some $k$ with $\frac{2p^2-2p-1}{2} < 2k < 2p^2-2p-4$ such that $x[-2k-1]$ is the target of a differential. 

Let $x = \alpha_1 \cdot y$. If $x$ is divisible by $p$, then we are done by Proposition \ref{prop: lee}, so suppose it is not. Then $x[-2k-1]$ survives to $E_{2p-2}$ for all $k$. We will show that there exists a $k$ in our desired range such that $d_{2p-2}(y[2p-2-2k-1]) = x[-2k-1]$. Note that since $p\alpha_1=0$ and $y \alpha_1 = x \neq 0$, $y$ is not divisible by $p$ and thus $y[2p-2-2k-1]$ survives to $E_{2p-2}$ for all $k$. 

The $d_{2p-2}$-differential in the Atiyah--Hirzebruch spectral sequence is induced by multiplication by $\alpha_1 \in \pi_{2p-3}(S^0)$. Since $\alpha_1$ is detected by the Steenrod operation $\mathcal{P}^1$ on mod $p$ cohomology, it suffices to show there exists $k$ with $\frac{2p^2-2p-1}{2} < 2k < 2p^2-2p-4$ such that $\mathcal{P}^1$ acts nontrivially on the generator of $H^{-2k-1}(L^\infty_{-2k-1};\mathbb{Z}/p)$. Since $\frac{2p^2-2p-1}{2} < \frac{2p^2-2p}{2} \equiv 0 \mod 2p$ and $2p^2-2p-4 \equiv -4 \mod 2p$, there exists some $k$ in our range with $-2k -1 \equiv -1 \mod 2p$. By Example \ref{exm:Steenrod}(2), $\mathcal{P}^1$ acts nontrivially on the generator of $H^{-2k-1}(L^\infty_{-2k-1};\mathbb{Z}/p)$. Therefore we have the claimed differential for this value of $k$. 
\end{proof}

\begin{example}\label{Exm:a1}
Inspecting \cite[Table A.3.4]{Rav86}, we see that the elements
$$\alpha_1 \beta_1 \in \pi_{13}(S^0), \quad \alpha_1 \beta_1^2 \in \pi_{23}(S^0), \quad \alpha_1\beta_2 \in \pi_{29}(S^0), \quad \alpha_1\beta_1\beta_2 \in \pi_{39}(S^0), $$
$$\alpha_1\beta_1^2\beta_2 \in \pi_{49}(S^0), \quad  \alpha_1\beta_2^2 \in \pi_{55}(S^0), \quad \alpha_1\beta_1 \beta_2^2 \in \pi_{65}(S^0), \quad \alpha_1 \gamma_2 \pi \pi_{84}(S^0),$$
$$\alpha_1 x_{81} \in \pi_{84}(S^0), \quad \alpha_1 \beta_{6/3} \in \pi_{85}(S^0), \quad \alpha_1\beta_1\gamma_2 \in \pi_{94}(S^0),$$
$$ \alpha_1\beta_1\beta_{6/3}\in \pi_{95}(S^0), \quad \alpha_1\beta_1^2\gamma_2 \in \pi_{104}(S^0)$$
satisfy the hypotheses of Theorem \ref{thm: alpha action}, so any exotic sphere with any of these $3$-local Pontryagin--Thom invariants admits a nontrivial $C_3$-action. Similar $5$-local examples follow from inspection of \cite[Table A.3.5]{Rav86}. 
\end{example}

\begin{example}\label{Exm:MRW}
The computations of Oka \cite{Oka76}, Smith \cite{Smi77}, Zahler \cite{Zah77}, and Miller--Ravenel--Wilson \cite{MRW77} provide infinite families of examples satisfying the hypotheses of Theorem \ref{thm: alpha action} for primes $p \geq 5$. Indeed, the first three authors produce infinite families of nontrivial elements in the $p$-local stable stems
$$\beta_{tp/j}, \quad t \geq 1, \ 1 \leq j \leq p-1,$$
and the second three authors prove that these elements are not divisible by $p$ \cite[Thm. 2.14]{MRW77}. The products $\alpha_1 \beta_{tp/j}$ are nonzero when $p$ does not divide $t$ and $3 \leq j \leq p-1$ by \cite[Thm. 2.15]{MRW77}. Thus we obtain $p-3$ infinite families of $p$-local Pontryagin--Thom invariants which guarantee the existence of a nontrivial $C_p$-action. Examples for $p=3$ can be gleaned from the recent work of Carrick and Davies \cite{CD26, Dav25}. 
\end{example}

\begin{theorem}\label{thm:alpha action 2}
Let $\Sigma$ be an exotic $n$-sphere with $PT_p(\Sigma) = [x] \in (\coker J_n)_{(p)}$. If $x \in \langle y, \alpha_1, \alpha_1 \rangle$ for some $y \in \pi_{n-4p+5}(S^0)_{(p)}$ which is not divisible by $p$, $\alpha_1$, or $\alpha_2$, and satisfying $p y  = 0$, $\alpha_1 y=0$, and $\alpha_2 y=0$, then $\Sigma$ admits a smooth nontrivial $C_p$-action. 
\end{theorem}

\begin{proof}
 By Theorem \ref{thm: detection by stable homotopy} and Proposition \ref{better prop:AHSS}, it suffices to show that $x[-2k-1]$ is the target of a differential in the Atiyah--Hirzebruch spectral sequence converging to $\pi_*Y^\infty_{-2k-1}(-k)$ for some $\frac{n+1}{2} < 2k < n-2$. 
 
If $x[-2k-1]$ is the target of a differential of length less than $4p-4$, then we are done, so suppose $x[-2k-1]$ survives to $E_{4p-4}$ for all $k$ in our range. The hypotheses on $y$ imply that $y[4p-4-2k-1]$ survives to $E_{4p-4}$ for all $k$. A computation similar to that in the proof of Theorem \ref{thm: alpha action} shows that there exists some $k$ with $\frac{n+1}{2} < 2k < n-2$ such that $\mathcal{P}^1$ acts nontrivially on the generators of $H^{-2k-1}(Y^\infty_{-2k-1}(-k);\mathbb{Z}/p)$ and $H^{2p-2-2k-1}(Y^\infty_{-2k-1}(-k);\mathbb{Z}/p)$. We then have
$$d_{4p-4}(y[4k-4-2k-1]) \subseteq \langle y, \alpha_1, \alpha_1 \rangle[-2k-1] = x[-2k-1]$$
by \cite[Thm. 4.1(2)]{HZ25} since this differential only depends on the $(4k-4-2k-1)$-skeleton of $Y^\infty_{-2k-1}(-k)$. 
\end{proof}

\begin{example}\label{Exm:TB}
Consulting \cite[Table A.3.4]{Rav86}, we see that the generators of the $3$-local stems in dimensions $37$, $45$, $47$, $52$, $75$, $93$, $99$, and $108$, as well as the elements $x_{81} \in \pi_{81}(S^0)$ and $\beta_1\mu \in \pi_{85}(S^0)$, all satisfy the hypotheses of Theorem \ref{thm:alpha action 2}. Additional $5$-local examples can be obtained from \cite[Table A.3.5]{Rav86}. 
\end{example}

\subsection{Realizing actions on the primary $\beta$-family}\label{SS:beta_t}

In this subsection we restrict to $p \geq 5$ and write $q = 2p-2$.  We will show that every exotic sphere $\Sigma$ with $PT_p(\Sigma)$ represented by an element $\beta_t$ in the the primary $\beta$-family (Example \ref{exm:beta_t}) admits a smooth nontrivial $C_p$-action. 

We start with the case $PT_p(\Sigma) = [\beta_1]$.

\begin{prop}\label{prop: beta_1}
For each prime $p \geq 5$, every exotic sphere $\Sigma$ with $PT_p(\Sigma) = [\beta_1] \in \coker(J_{2p^2-2p-2})$ admits a smooth nontrivial $C_p$-action. 
\end{prop}

\begin{proof}
    Let $\ell = -pq/2-1$. By Theorem \ref{thm: detection by stable homotopy} and Proposition \ref{better prop:AHSS}, it suffices to show that $\beta_1[\ell]$ is the target of a differential in the Atiyah--Hirzebruch spectral sequence converging to $\pi_*Y^\infty_{\ell}(-pq/4)$.
    
    If $\beta_1[\ell]$ is the target of a $d_r$-differential for $r<(p-1)q$, then we are done, so suppose it survives to $E_{(p-1)q}$. Let $u = pq/2-q-1$. We claim there is a differential
    $$d_{(p-1)q}(\alpha_1[u]) = \beta_1[\ell].$$ 

    We first check that $\alpha_1[u]$  survives to $E_{(p-1)q}$. Since $u \equiv 1 \mod 2p$, the action of $\mathcal{P}^1$ on the generator of $H^{u}(Y^\infty_\ell(-pq/4);\mathbb{Z}/p)$ is trivial (Example \ref{exm:Steenrod}(2)). It follows that $\alpha_1[u]$ is not the target of a differential. On the other hand, we claim $\alpha_1[u]$ is a $d_r$-cycle for $r<(p-1)q$ for degree reasons. Indeed,  $Y^\infty_\ell(-pq/4)$ only has cells in congruence classes $u$ modulo $q$, so if  $d_r(\alpha_1[u]) = x[k]$, then $k \equiv u+1 \mod q$ and thus $|x| \equiv |\alpha_1| - 1 \mod q$. But for $r<(p-1)q$, we must also have $|x| < |\alpha_1| + (p-1)q - 1 = pq-2$. In that range, the only nontrivial elements in $\pi_*(S^0)$ are in $\pi_0(S^0)$ (irrelevant for degree reasons) or in the image of $J$, in which case their degree is congruent modulo $q$ to $|\alpha_1| = q-1$ (Section \ref{SS:imJ}). Therefore $d_r(\alpha_1[u])=0$ for $r < (p-1)q$, so $\alpha_1[u]$ survives to $E_{(p-1)q}$. 

    Now we compute $d_{(p-1)q}(\alpha_1[u])$. Let $K$ be the $u$-skeleton of $Y^\infty_{\ell}(pq/4)$. The $d_{(p-1)q}$-differential we are interested in identifies with the $K$-Toda bracket $\langle K \rangle (\alpha_1)$ as defined in \cite[Sec. 4]{Beh06}. The action of $\mathcal{P}^1$ on $H^{u-iq}(K;\mathbb{Z}/2)$ is nontrivial for each $0 < i < p$ by Example \ref{exm:Steenrod}(2), so there is a chain of $p-1$ $\alpha_1$-attaching maps from the top cell to the bottom cell of $K$. It follows that 
    $$\langle K \rangle(\alpha_1) = \langle \alpha_1, \ldots, \alpha_1 \rangle = \beta_1,$$
    where the middle Toda bracket contains $p$ terms. Thus we have the claimed $d_{(p-1)q}$-differential. 
\end{proof}

To handle the cases where $PT_p(\Sigma) = \beta_t$ with $t \geq 2$, we adopt a different approach. Recall from Example \ref{exm:beta_t} that $\beta_t$ is represented by the composite
$$S^0 \xrightarrow{i} V(1) \xrightarrow{v_2^t} \Sigma^{-t(p+1)q} V(1) \xrightarrow{c} S^{2p - t(p+1)q}.$$ 
We will lift the $v_2$-self-map of $V(1)$ to a degree in $RO(C_p)$ such that the  Greek letter construction in $C_p$-spectra lies in a topologically stable degree when $t \geq 2$.

Our proof relies on the following calculation of Sadofsky \cite[Lem. 2.4.6]{Sad92}. Let $DV(1)$ denote the Spanier--Whitehead dual of $V(1)$, so $[V(1),V(1)]_* \cong \pi_*(V(1) \wedge DV(1))$ and we may regard $v_2$ as an element in $\pi_{(p+1)q}(V(1) \wedge DV(1))$. 

\begin{lemma}[Sadofsky]\label{lem:sadofsky}
    Let $p \geq 5$. For all $k < 2pq-4$, the group $\pi_k(V(1) \wedge DV(1))$ vanishes unless $k \equiv 0, -1, \ldots, -5 \mod q$. For $k \equiv 0 \mod q$, the only nontrivial elements in this range are $1 \in \pi_0(V(1) \wedge DV(1))$ and $v_2 \in \pi_{(p+1)q}(V(1) \wedge DV(1)$. 
\end{lemma}

Abusing notation, let $V(1)$ denote the $C_p$-spectrum obtained by equipping $V(1)$ with a trivial $C_p$-action. Let $\bar{q} = \lambda(p-1) \in RO(C_p)$. 

\begin{prop}
    Let $p \geq 5$. There exists a map of $C_p$-spectra
    $$\bar{v}_2: \Sigma^{q+p\bar{q}}V(1) \to V(1)$$
    such that 
    $$\res_{q+p\bar{q}}(\bar{v}_2) = [v_2: \Sigma^{(p+1)q}V(1) \to V(1)].$$
\end{prop}

\begin{proof}
    By the analogue of Lemma \ref{null lemma} in which $S$ is replaced by $V(1) \wedge DV(1)$, it suffices to show that the class $v_2[-pq-1]$
    is the target of a differential in the Atiyah--Hirzebruch spectral sequence converging to $\pi_*(V(1) \wedge DV(1) \wedge L^\infty_{-pq-1})$. We will show
    $$d_{pq+q+1}(1[q]) = v_2[-pq-1].$$
    Note that the classes $v_2[-pq-1]$ and $1[q]$ are in filtrations congruent to $-1$ and $0$ modulo $q$, so it is equivalent to prove the differential in the Atiyah--Hirzebruch spectral sequence converging to $\pi_*(V(1) \wedge DV(1) \wedge L^\infty_{-pq-1}(0))$.
    
    By Lemma \ref{lem:sadofsky}, the classes $v_2[-pq-1]$ and $1[q]$ survive to the $E_{(p+1)q+1}$-page for sparseness reasons. By Example \ref{exm:Steenrod}(3), the Milnor primitive $Q_2$ acts nontrivially on the generator of $H^{-pq-1}(L^\infty_{-pq-1}(0);\mathbb{Z}/p)$. Compare with Figure \ref{Fig:A-modules}. The claimed differential follows from the fact that $Q_2$ detects multiplication by $v_2$ in $\pi_*(V(1) \wedge DV(1))$. 
\end{proof}

\begin{definition}
    Let $p \geq 5$. For all $t \geq 2$, define $\bar{\beta}_t \in \pi_{t(q+p\bar{q})-2p}^{C_p}(S^0)$ to be the class of the composite
    $$S^0 \xrightarrow{i} V(1) \xrightarrow{\bar{v}_2^t} \Sigma^{-t(q+p\bar{q})} V(1) \xrightarrow{c} S^{2p-t(q+p\bar{q})}.$$
\end{definition}

By construction, $\res (\bar{\beta}_{t}) = \beta_t$. It is easy to check that $|\bar{\beta}_t|$ is topologically stable for all $t \geq 2$ (this is where we need $t \geq 2$, since for $t=1$, the composite does not lie in an actual representation). We obtain the following using Theorem \ref{thm: detection by stable homotopy2}.

\begin{cor}\label{cor: beta_t}
    Let $p \geq 5$. If $\Sigma$ is an exotic sphere with $PT_p(\Sigma) = [\beta_t] \in \coker(J)$ with $t \geq 2$, then $\Sigma$ admits a smooth $C_p$-action such that $\Sigma$ is equivariantly homeomorphic to $S^{t(q+p\bar{q})-2p}$. 
\end{cor}

\subsection{Realization via the Mahowald invariant}\label{SS:MI}

Throughout this subsection we work in the $p$-complete setting where $p$ is an odd prime. Let $a_\Yright: S^0 \to S^\Yright$ denote the Euler class of the spoke sphere (Definition \ref{def:spoke}). 

\begin{construction}
    Let $x \in \pi_m(S^0)$. The geometric fixed points functor defines a homomorphism
    $$\Phi^{C_p}: \pi_m^{C_p}(S^0) = [S^m,S^0]^{C_p} \to [S^m,S^0] = \pi_m(S^0).$$
    For each lift $\tilde{x}$ of $x$ along $\Phi^{C_p}$, consider the set of elements in $\pi_\star^{C_p}(S^0)$ 
    $$M_{a_\Yright}^{C_p}(\tilde{x}) = \{ z : \tilde{x} = a_\Yright^i z, \text{ $\tilde{x}$ is not divisible by $a_\Yright^{i+1}$}\}.$$
    Among all the elements in $M_{a_\Yright}^{C_p}((\Phi^{C_p})^{-1}(x))$, pick an element $\tilde{y}$ in degree $V = m+\ell \Yright$ with $\ell$ maximal. Then $y := \res_{m+\ell \Yright}(\tilde{y})$ is the \emph{Mahowald invariant} of $x$, denoted $M(x)$. 
\end{construction}

The following theorem gives an odd-primary analogue of a theorem of Stolz \cite{Sto88}. Schultz stated a similar result \cite[Thm. 3.7(i)]{Sch85} but without a complete proof.

\begin{theorem}\label{thm:MI}
    If $\Sigma$ is an exotic $n$-sphere such that $PT_p(\Sigma) = [M(x)]$ for some $x \in \pi_m(S^0)$ with $n-m$ even, then $\Sigma$ admits a smooth nontrivial $C_p$-action with fixed points of codimension $n-m$. 
\end{theorem}

\begin{proof}
    Say $y \in M(x)$. Since $n-m$ is even, $y$ is the restriction of a map $S^{k\lambda} \to S^{-m}$ since $(a_\Yright \wedge id) \circ a_\Yright$ factors through $a_\lambda$ (cf. \cite[Sec. 3]{HZ25}), i.e., $y$ is the restriction of an element in $\pi_{m+k\lambda}^{C_p}(S^0)$. By Jones' theorem \cite{Jon85}, we have $|y| \geq p |x|$, so $k \geq \frac{(p-1)m}{2}$. Therefore $m+k\lambda$ is topologically stable, so by Theorem \ref{thm: detection by stable homotopy2}, we obtain the desired action. 
\end{proof}

The definition of Mahowald invariant we use here is a specialization of the definition appearing in \cite[Sec. 1.4]{HLSX22}. This agrees with the more classical definition involving $L^\infty_k$ from  \cite{Sad92, MR93}, so we may invoke computations using the classical definition to obtain examples. 

\begin{example}
    For $p \geq 5$, Sadofsky \cite{Sad92} and Mahowald--Ravenel \cite{MR93} showed $M(\alpha_{p/2}) = \beta_{p/2}$, and for $p=3$, Behrens \cite{Beh06} showed that $M(\alpha_{3/2}) = -\beta_{3/2}$ and $M(\alpha_{6/2}) = \beta_{6/2}$. The gaps in dimensions between each $\alpha_{i/j}$ and its Mahowald invariant $\pm \beta_{i/j}$ is even. Therefore every exotic sphere $\Sigma$ with $PT_p(\Sigma) = [\beta_{p/2}]$ admits a smooth nontrivial $C_p$-action. If instead $PT_3(\Sigma) = [\beta_{6/2}]$, then $\Sigma$ admits a smooth nontrivial $C_3$-action. 
\end{example}

\subsection{Realization using multiplicative structure}\label{SS:Mult}

We may leverage the ring structures of the $RO(C_p)$-graded and classical stable stems to obtain further examples. 

\begin{prop}\label{prop:prod}
Suppose $x \in \pi_n(S^0)$ and $y \in \pi_m (S^0)$ admit lifts $\tilde{x} \in \pi_V^{C_p}(S^0)$ and $\tilde{y} \in \pi_W^{C_p}(S^0)$ along $\res_V$ and $\res_W$, respectively, with $V$ and $W$ topologically stable $C_p$-representations. Then the product $\tilde{x} \cdot \tilde{y} \in \pi_{V+W}^{C_p}(S^0)$ is a lift of the product $x \cdot y \in \pi_{n+m}(S^0)$.
\end{prop}

\begin{proof}
This follows from the observations that restriction is a ring map, i.e., 
$$\res_{V + W}(\tilde{x} \cdot \tilde{y}) = \res_V(\tilde{x}) \cdot \res_W(\tilde{y}) \in \pi_{n+m}(S^0),$$
along with the observation that if $V$ and $W$ are topologically stable $C_p$-representations, then so is their sum $V + W$. 
\end{proof}

\begin{cor}\label{cor:products}
Let $\Sigma$ be an exotic sphere with $PT_p(\Sigma) = [xy] \in coker(J_{n+m})$ a product of elements $x \in \pi_n(S^0)$ and $y \in \pi_m(S^0)$ which admit lifts $\tilde{x} \in \pi_V^{C_p}(S^0)$ and $\tilde{y} \in \pi_W^{C_p}(S^0)$ along $\res_V$ and $\res_W$, respectively, with $V$ and $W$ topologically stable $C_p$-representations. Then $\Sigma$ admits a smooth nontrivial $C_p$-action. 
\end{cor}

We can now prove one of our main applications. 

\begin{proof}[{Proof of Theorem \ref{thm: low dims}}]
    Let $\Sigma$ be an exotic $n$-sphere, $n < 2p^3-2p^2+2p-5$. By Proposition \ref{prop: lee}, it suffices to produce actions on exotic spheres $\Sigma$ with $PT_p(\Sigma) \neq 0$. Say $PT_p(\Sigma) = [x] \neq 0 \in \coker(J_n)_{(p)}$. 
    
    As mentioned in Remark \ref{rmk:low-dims}, the methods of \cite[Sec. 7]{Rav86} show that $\pi_{< 2p^3-2p^2+2p-5}(S^0)_{(p)}$ consists of products of elements in the set $A := \{p, \bar{\alpha}_t, \beta_t\}_{t \geq 1} \subset \pi_*(S^0)_{(p)}$, where $\bar{\alpha}_t$ is the generator of $\im(J_{t(2p-2)-1})_{(p)}$ and $\{\beta_t\}_{t \geq 1}$ is the primary $\beta$-family (Example \ref{exm:beta_t}). Corollary \ref{cor:products} implies that it suffices to show that $\Sigma$ admits a $C_p$-action whenever $x \in A$. 
    
    The case $x=p$ is handled by Proposition \ref{prop: lee}, the case $x=\bar{\alpha}_t$ follows from Theorem \ref{thm: detection by stable homotopy2} using the fact that $[\bar{\alpha}_t]=0 \in \coker(J)_{(p)}$, and the case $x = \beta_t$ is handled by Proposition \ref{prop: beta_1} if $t=1$ and Corollary \ref{cor: beta_t} if $t>1$. 
\end{proof}

In higher dimensions, products of infinite families in the stable stems have been studied extensively. We refer to \cite{WZZ24} for some recent discussion. Rather than an exhaustive analysis, we give two examples, both of which rely on Theorem \ref{thm: asymptotic} which will be proven in the next subsection. 

\begin{example}\label{Exm:Shi}
Let $p=3$. By Theorem \ref{thm: asymptotic}, any exotic sphere with Pontryagin--Thom invariant represented by $\beta_{9t+i}$ $i = 0, 1, 2, 5, 6$, admits a smooth nontrivial $C_3$-action for $t \gg 0$. K. Shimomura \cite{Shi00} showed $\beta_{9t+i}\beta_1^i \neq 0$ for $i < 5$, so any exotic sphere with these Pontryagin--Thom invariants (for $t \gg 0$) also admits a smooth nontrivial $C_3$-action. Numerous other examples can be obtained from \cite{CD26, Dav25}.
\end{example}

\begin{example}\label{Exm:KS}
Let $p \geq 7$. By Theorem \ref{thm: asymptotic}, any exotic sphere with Pontryagin--Thom invariant represented by one of the elements $\gamma_t$ in the primary $\gamma$-family \cite{MRW77} admits a smooth nontrivial $C_p$-action for $t \gg 0$. Kato and Shimomura \cite{KS12} showed that the products $\alpha_1 \gamma_t$ are nontrivial whenever $p$ does not divide $t(t^2-1)$. Thus any exotic sphere with these Pontryagin--Thom invariants (for $t \gg 0$) also admits a smooth nontrivial $C_p$-action. 
\end{example}

Recall that the $RO(C_p)$-graded stable stems $\pi_\star^{C_p}(S^0)$ are a module over the classical stable stems $\pi_*(S^0)$: if $\tilde{x} \in \pi_V^{C_p}(S^0)$ and $\beta \in \pi_m(S^0)$, then $y \cdot \tilde{x} \in \pi_{V+m}^{C_p}(S^0)$ is represented by the composite
$$S^V \xrightarrow{\tilde{x}} S^0 \xrightarrow{\Sigma^{-m} y'} S^{-m},$$
where $y'$ is $y$ viewed as a map between spheres with trivial $C_p$-action. With this module structure, the restriction map
$$\res_\star: \pi_\star^{C_p}(S^0) \to \pi_*(S^0)$$
is a map of $\pi_*(S^0)$-modules. This  implies the following. 

\begin{prop}
The image of $\res_\star$ in $\pi_*(S^0)$ is an ideal. 
\end{prop}

\begin{cor}
    Suppose $x \in \pi_n(S^0)$ admits a lift $\tilde{x} \in \pi_V^{C_p}(S^0)$ for some topologically stable representation $V$. Then for all $y \in \pi_m(S^0)$ with $m < n-2|V^{C_p}|-1$, the product $x y \in \pi_{n+m}(S^0)$ admits a lift along $\res_W$ for some topologically stable $C_p$-representation $W$. 
\end{cor}

\begin{proof}
 The previous proposition guarantees that $y' \cdot \tilde{x} \in \pi_{V+m}^{C_p}(S^0)$ is a lift of $x y$, so we only need to check that $W=V+m$ is topologically stable; this follows easily from the observation that $|W^{C_p}| = |V^{C_p}|+m$ and $|W| = |V|+m$.
\end{proof}

\begin{example}
    Corollary \ref{cor: beta_t} implies that for all $t \geq 2$, $\beta_t \in \pi_{t(p+1)(2p-21)-2p}(S^0)$ admits a lift to $\pi_{V_t}$, where 
    $$V_t = t(2(2p-2)+(p-1)^2\lambda$$
    is topologically stable. It follows that for all $y \in \pi_m(S^0)$ with $m < t(p-3)(2p-2)-6p-1$, the element $y \beta_t$ lifts to a topologically stable dimension. 
\end{example}

\section{Asymptotic realization for $v_n$-families}\label{SS:asymptotic}

We have seen above that any exotic sphere $\Sigma$ with $PT_p(\Sigma)$ represented by an element in the primary $\alpha$- or $\beta$-family admits a smooth nontrivial $C_p$-action. In this final section, we prove Theorem \ref{thm: asymptotic}, which says that an analogous result holds asymptotically for the following general type of periodic infinite family.

\begin{definition}[$v_n$-families]\label{Def:vnFamily}
A sequence of elements in the stable stems, $\{x_m\}_{m \geq 1} \subseteq \pi_*(S^0)$, is a \emph{$v_n$-family} if there exists a type $n$ finite complex $X$ with $v_n$-self-map $v: \Sigma^d X \to X$, an element $a \in \pi_sX$, and an element $b \in \pi^tX$, such that for all $m \geq 0$, the following diagram commutes:
\[
\begin{tikzcd}
S^{s+md} \arrow{r}{x_m} \arrow[swap,"\Sigma^{md}a",d] & S^{t} \\
\Sigma^{md}X \arrow{r}{v^m} & X \arrow[swap,"b",u]
\end{tikzcd}
\]
We say a $v_n$-family $\{x_m\}_{m \geq 0}$ is \emph{nonvanishing} if $x_m \neq 0$ for all $m \geq 0$. 
\end{definition} 

Precisely, Theorem \ref{thm: asymptotic} says that if $\{\Sigma_m\}_{m \geq 1}$ is a family of exotic spheres whose $p$-local Pontryagin--Thom invariants are represented by such a  $v_n$-family $\{x_m\}$, then there exists $M \geq 1$ such that $\Sigma_m$ admits a smooth nontrivial $C_p$-action for all $m \geq M$. 

To prove the theorem, it suffices to show that almost all the $x_m$ factor through $L_{-2k}^{\infty} \xrightarrow{t_{-2k}} S^{-2k}$ for some $k$ satisfying the stability condition $ \frac{|x_m|}{2} + \frac{1}{2} < 2k < |x_m|-2$.

Here is an outline of our proof of this.  

By the Kahn-Priddy theorem \cite{KP78}, {\em every} 
$x \in \pi_*(S^0)$ of positive degree factors through the $C_p$-transfer map $L_{0}^{\infty}=BC_{p+} \xrightarrow{t_0} S^{0}$, and thus through $L_{0}^r \xrightarrow{t_0} S^{0}$ for some $r$.  Let $r(x)$ be the minimal such $r$.

As shown in Corollary \ref{james periodicity cor}, James periodicity applied to $L_{-1}^{r(x)}$ tells us that $x$ will factor through 
$L_{-2k}^{r(x)-2k} \xrightarrow{t_{-2k}} S^{-2k}$ for $k$ divisible by 
$p^{\lfloor \frac{r(x)+2}{2p-2} \rfloor}$.

In the next subsection we identify when $r(x)$ allows us to find such a $k$ that  also satisfies the stability condition: in this case, $x$ is termed ephemeral.  Then, making use of the Kahn--Priddy theorem in a stronger way,  we check that almost all the elements in a $v_n$-family are ephemeral.

\subsection{Ephemerality}

\begin{definition}\label{Def:ephemeral}
An element $x \in \pi_n(S^0)$ is \emph{ephemeral} if $r(x) < (2p-2) \log_p(\frac{n-5}{4})-2$.  
\end{definition}

\begin{remark}
The condition that $x \in \pi_n(S^0)$ is ephemeral is equivalent to the existence of an $r < (2p-2)\log_p(\frac{n-5}{4})-2$ such that the composite
$$S^{n-1} \xrightarrow{x} S^{-1} \xrightarrow{i_{-1}} L^r_{-1}$$
is nullhomotopic, which in turn is equivalent to the condition that the class $x[-1]$ is the target of a $d_r$-differential in the Atiyah--Hirzebruch spectral sequence converging to $\pi_* L^{r-1}_{-1}$. We call $x$ ephemeral because the class $x[-1]$ is ``short-lived" (relative to the dimension of $x$) in the Atiyah--Hirzebruch spectral sequence for $\pi_* (L^\infty_{-1})$. 
\end{remark}

\begin{theorem}\label{thm:ephem}\label{cor:ephemAction}
Let $\Sigma$ be an exotic sphere with $PT_p(\Sigma) = [x] \in \coker(J_n)$. If $x$ is ephemeral, then $\Sigma$ admits a smooth $C_p$-action such that it is equivariantly homeomorphic to $S^V$ for some topologically stable $C_p$-representation $V$. 
\end{theorem}

\begin{proof}
By Theorem \ref{thm: detection by stable homotopy}(2), it suffices to show that $x: S^{n-2k} \to S^{-2k}$ factors through $\bar{t}_{-2k}: \bar{L}^\infty_{-2k} \to S^{-2k}$ for some $\frac{n+1}{4} < k < \frac{n-2}{2}$. By definition, there is a commutative diagram
\[
\begin{tikzcd}
    & & & S^{n} \arrow{d}{x} \arrow[dlll,dashed] \\
    L_{0}^{r(x)} \arrow{r} & L^\infty_{0} \arrow{r} & \bar{L}^\infty_{0} \arrow{r}{\bar{t}_{0}} & S^{0}.
\end{tikzcd}
\]
Using James periodicity (Corollary \ref{james periodicity cor}), we obtain a commutative diagram
\[
\begin{tikzcd}
    & & & S^{n-2k} \arrow{d}{x} \arrow[dlll,dashed] \\
    L_{-2k}^{-2k+r(x)} \arrow{r} & L^\infty_{-2k} \arrow{r} & \bar{L}^\infty_{-2k} \arrow{r}{\bar{t}_{-2k}} & S^{-2k}
\end{tikzcd}
\]
for each $k$ divisible by $p^{\lfloor \frac{r(x)+2}{2p-2} \rfloor}$.  A $k$ of this form also satisfying $\frac{n+1}{4} < k < \frac{n-2}{2}$ will certainly exist if 
$$ p^{(\frac{r(x)+2}{2p-2})} <   \frac{n-2}{2} - \frac{n+1}{4}.  $$
This rewrites as the inequality
$$ r(x) < (2p-2)\log_p(\frac{n-5}{4})-2,$$
which holds because $x$ is ephemeral.

\end{proof}

\subsection{An application of the Kahn--Priddy theorem}

To understand when elements are ephemeral, we describe in more detail what the Kahn--Priddy Theorem tells us.  

We recall that the transfer map $t_0: L^\infty_0 \rightarrow S^0$ factors through the projection onto the wedge summand $L^\infty_0(0)$ as the composite
${BC_p}_+ \simeq L^\infty_0 \to L^\infty_0(0) \simeq B\Sigma/p_+ \xrightarrow{t} S^0$. 

As in \cite{k83}, call a spectrum $Z$ \emph{spacelike} if it is a wedge summand of a suspension spectrum. The Kahn--Priddy Theorem \cite{KP78}, as interpreted in \cite{k83}, says the following.

\begin{theorem}
For all connected spacelike spectra $Z$, the map
\[
[Z, L^\infty_0]_{(p)} \xrightarrow{t_*} [Z, S^0]_{(p)}
\]
and thus also the map
\[
[Z, L^\infty_0]_{(p)} \xrightarrow{(t_0)_*} [Z, S^0]_{(p)}
\]
are surjective after localization at $p$.
\end{theorem}

Combined with an easy argument using S-duality, this theorem implies the following. 

\begin{theorem}[{\cite[Theorem 3.2(b)]{k86}}] \label{thm:vN} 
Let $X$ be a finite spectrum and let $N$ be minimal such that $\Sigma^N(X \wedge DX)$ is spacelike and connected. Let $v: \Sigma^d X \rightarrow X$ be a self-map with $d>0$. Then, if $Md\geq N$, there is a factorization
\[
\begin{tikzcd}
& \Sigma^{Md}X \arrow[dl,dashed] \arrow{d}{v^M} \\
L^\infty_0 \wedge X \arrow{r}{t_0 \wedge 1} &  X.
\end{tikzcd}
\]
\end{theorem}

\subsection{Proof of Theorem \ref{thm: asymptotic}}

By Theorem \ref{thm:ephem}, it suffices to show that all but finitely many elements in a $v_n$-family $\{x_m\}$ are ephemeral. In other words, it suffices to show that for all but finitely many $m$, $r(x_m) < (2p-2)\log_p(\frac{|x_m|-5}{4})-2$, 

Since $\displaystyle \lim_{m \rightarrow \infty} |x_m| = \infty$, this follows from the next proposition.

\begin{theorem}\label{Cor:Asymptotic}
Let $\{x_m\}_{m \geq 0}$ be a $v_n$-family. The set of numbers $\{r(x_m)\}$ is bounded. Thus $x_m$ is ephemeral for all $m \gg 0$. 
\end{theorem}

\begin{proof}  By definition, $x_m$ is the composite
$$ S^{s+md} \xrightarrow{a} \Sigma^{md}X \xrightarrow{v^m} X \xrightarrow{b} S^t$$
for fixed maps $a: S^s \rightarrow X$, $v: \Sigma^d X \rightarrow X$, and $b: X \rightarrow S^t$.

By Theorem \ref{thm:vN}, there exists $M \geq 0$ such that $v^M: \Sigma^{Mk}X \to X$ factors through $L^\infty_0  \wedge X \xrightarrow{t_0 \wedge 1} X$. Since $X$ is finite-dimensional, this factorization in turn factors  through $L^r_0 \wedge X \xrightarrow{t_0 \wedge 1} X$ for some finite $r$. 

For all $m \geq M$, we then have the following commutative diagram:
\[
\begin{tikzcd}
S^{s+md} \arrow{r}{a} & \Sigma^{md}X \arrow{r}{v^{m-M}} & \Sigma^{Md}X \arrow{r}{v^M} \arrow[dr,dashed] &  X \arrow{r}{b} & S^{t} \\
 & & & L^r_0 \wedge X \arrow{u}{t_0 \wedge 1} \arrow{r}{1 \wedge b} & L^r_0 \wedge S^{t} \arrow{u}{t_0 \wedge 1}.
\end{tikzcd}
\]
This implies that $r(x_m) \leq r$ for all $m \geq M$ and the theorem follows. 
\end{proof}

\begin{remark}
    The set of ephemeral elements in $\pi_*(S^0)$ is an ideal: with $r(x)$ defined as above, it is easy to see that $r(x y) \leq \max\{r(x),r(y)\}$. 
\end{remark}

\begin{remark}  The authors wonder if there is some sense in which most elements in $\pi_*(S^0)$ are elements of a $v_n$-family as defined here.
    \end{remark}

\bibliographystyle{alpha}
\bibliography{master}

\end{document}